\documentclass[11pt]{amsart}

\usepackage[T1]{fontenc}
\usepackage{lmodern}
\usepackage[margin=1.1in]{geometry}
\usepackage{amsmath,amssymb,mathtools}
\usepackage{microtype}
\usepackage{enumitem}
\usepackage{array,booktabs,longtable}
\numberwithin{equation}{section}
\numberwithin{table}{section}
\usepackage{aliascnt}
\usepackage[colorlinks=true,linkcolor=blue,citecolor=blue,urlcolor=blue]{hyperref}
\usepackage{cleveref}
\usepackage{graphicx} 
\hypersetup{
  pdftitle={Permutahedral classes and the Hodge--Riemann relations for matroids},
  pdfauthor={Spencer Backman}
}

\makeatletter
\renewcommand{\@makefntext}[1]{%
  \raggedright\noindent\@makefnmark\hspace{2mm}#1%
}
\makeatother

\newtheorem{theorem}{Theorem}[section]
\newaliascnt{proposition}{theorem}
\newtheorem{proposition}[proposition]{Proposition}
\aliascntresetthe{proposition}
\newaliascnt{lemma}{theorem}
\newtheorem{lemma}[lemma]{Lemma}
\aliascntresetthe{lemma}
\newaliascnt{corollary}{theorem}
\newtheorem{corollary}[corollary]{Corollary}
\aliascntresetthe{corollary}
\theoremstyle{definition}
\newaliascnt{definition}{theorem}
\newtheorem{definition}[definition]{Definition}
\aliascntresetthe{definition}
\newaliascnt{example}{theorem}

\aliascntresetthe{example}
\theoremstyle{remark}
\newaliascnt{remark}{theorem}
\newtheorem{remark}[remark]{Remark}
\aliascntresetthe{remark}

\newcommand{\R}{\mathbb R}
\newcommand{\rk}{\operatorname{rk}}
\newcommand{\cl}{\operatorname{cl}}

\newcommand{\In}{\operatorname{In}}
\newcommand{\Span}{\operatorname{span}}

\title[Permutahedral classes and Hodge--Riemann]{Permutahedral classes\\ and the Hodge--Riemann relations for matroids}
\author{Spencer Backman}
\address{Department of Mathematics and Statistics, University of Vermont, Burlington, VT.}
\email{sbackman@uvm.edu}

\begin{document}

\begin{abstract}
Let $\Pi(v)$ be the permutahedron which is the convex hull of the $S_n$-orbit of the vector $v$ in $\mathbb{R}^n$, and let $L_M^{\Pi(v)}$ denote the restriction of the support function of $\Pi(v)$ to the Bergman fan of a matroid $M$ with $n$ elements.  We demonstrate that, along a one-parameter family of vectors $v$, the Hodge--Riemann forms for $L_M^{\Pi(v)}$, after diagonal changes of basis, converge
to a direct sum of Hodge--Riemann forms for products of projective spaces.
The nondegeneracy and signatures of the limiting forms, together with Poincaré duality, imply Hard Lefschetz and the Hodge--Riemann relations for classes $L_M^{\Pi(v)}$ sufficiently near the limit.  By a standard argument, this implies the K\"ahler package for the full ample cone in the Chow ring of a matroid.  The proof uses the simplicial generators, the local pullback and Gysin formulas for a
flat, and a monomial basis coming from the \(\alpha\)-decomposition of a matroid, which is closely related to the nested monomial basis.  A novel feature of this proof of the K\"ahler package is that it does not involve any toric modifications -- the entire proof takes place within a single Bergman fan.  \end{abstract}

\raggedbottom
\maketitle

\vfill
\vbox{\tableofcontents\unskip}
\clearpage
\flushbottom

\section{Introduction}

Adiprasito--Huh--Katz~\cite{AHK} proved that the Chow ring of a matroid $M$ satisfies the K\"ahler package: Poincar\'e duality, Hard Lefschetz, and the Hodge--Riemann relations, with respect to the cone of strictly convex functions on the Bergman fan of $M$.\footnote{The work \cite{AHK} focuses on the case of the maximal building set. For general building sets, the K\"ahler package is proved in \cite{PP} and \cite{ADH}.}   
As an application, they positively resolved Rota's conjecture on the log-concavity of the coefficients of the characteristic polynomial of a matroid~\cite{AHK}.  Their proof of the K\"ahler package is quite difficult, and their work has led to incredible advances in matroid theory.   Philosophically, the Adiprasito--Huh--Katz argument is inspired by McMullen's combinatorial proof of the K\"ahler package for simple polytopes~\cite{McMullen}.\footnote{See~\cite{FK} for exposition on McMullen's proof in the setting of toric Chow cohomology rings.}   McMullen's proof proceeds by a certain double induction.  
First, it follows the process of sweeping a hyperplane along a simple polytope and the combinatorial changes which occur when passing a vertex -- these are referred to as \emph{flips} and correspond to bistellar operations on the normal fan.  This sweeping allows one to transform any simple polytope into a simplex.  The second inductive operation which McMullen utilized is the passage to facets of the polytope.  
The proof in AHK is also a double induction, utilizing matroidal analogues of flips and the passage to facets~\cite{AHK}.

Subsequently, there have been a few additional proofs of the K\"ahler package for matroids \cite{BHMPW,PP,APfans,HKY,Hsiao,ADH}, e.g. the semismall decomposition proof of Braden--\allowbreak Huh--\allowbreak Matherne--\allowbreak Proudfoot--\allowbreak Wang which proceeds by single-element deletions~\cite[Section 4]{BHMPW}.  However, it is notable that all of these proofs employ some version of the doubly inductive paradigm.  In particular, all of these proofs require some interpolation between the Bergman fan in question and some simpler fan which involves, perhaps implicitly, a sequence of toric blow-ups, blow-downs, and additional geometric operations on fans.  On the other hand, starting with Backman--Eur--Simpson \cite{BES}, there have been several flip-free proofs of Poincar\'e duality~\cite{BES,BDF,DR,PP,Larson}, as well as proofs of the Hodge--Riemann relations in degree 1 \cite{BES,BL,NOR,Ross}.  The latter result is sufficient to establish Rota's conjecture, and the proofs use Lorentzian polynomials~\cite{BH,AOV,ALOV} or closely related Alexandrov--Fenchel type arguments. The present article provides the first proof of the K\"ahler package for matroids which does not require any matroidal analogue of flips -- the entire proof takes place within a single Bergman fan.  In contrast to the previous degree 1 arguments, we no longer have access to the theory of Lorentzian polynomials.

We begin by drawing attention to a conceptual difference between Hodge theory for polytopes and matroids.  There is no universal fan which refines the normal fans of all simple polytopes of a fixed dimension.  
Moreover, there is nothing resembling some sort of universal ample class for polytopes, and flips are, in a sense, tailored to address this lack of canonicity.  On the other hand, all Bergman fans of matroids on a fixed number of elements are subfans of the braid arrangement.  The Chow ring of the braid arrangement has a distinguished family of ample classes, namely the permutahedra:  these are the convex hulls of the $S_n$-orbits of points with distinct entries.  
The support functions of these polytopes restrict to give ample classes in the Chow ring of any matroid.  The existence of these canonical ample classes led the author to hope that one might investigate the Hodge--Riemann forms with respect to powers of these permutahedral classes and directly prove that they satisfy the Hodge--Riemann relations without appealing to flipping.  If one were able to verify the Hodge--Riemann relations for a single permutahedral class, it was clear that one could then apply the second inductive aspect of McMullen's argument, i.e. restrictions to stars of rays, to deduce the hard Lefschetz theorem and the Hodge--Riemann relations for matroids~\cite[Propositions 7.15--7.16]{AHK}.  The author previously attempted to investigate this idea with Christopher Eur and Connor Simpson while working on \cite{BES}; however, we were unable to discern any notable patterns in the relevant Gram matrices.

The author recently decided to revive this idea and utilize AI for searching for patterns in the large permutahedral Gram matrices.  This investigation was successful and the current article carries out this line of argumentation for establishing a flip-free proof of the K\"ahler package for matroids (assuming earlier flip-free proofs of Poincar\'e duality).  
The main result (\Cref{thm:matrix-limit} and \Cref{cor:perm-limit}) is that, for a well-chosen one-parameter family of permutahedral classes, the Hodge--Riemann forms, after a diagonal change of basis, converge to a direct sum of Hodge--Riemann forms for products of projective spaces.  From this result, we deduce the Hodge--Riemann relations for permutahedral classes sufficiently near this limit, and the second inductive aspect of McMullen's methodology applies to extend HR to the entire combinatorial ample cone.  Notably, the proof of the main result makes central use of a monomial basis derived from the $\alpha$-decomposition of the Chow ring of a matroid due to Braden--Huh--Matherne--Proudfoot--Wang~\cite[Theorem 1.8]{BHMPW}\footnote{We note that although this $\alpha$-decomposition is introduced in the article about the semismall decomposition of a matroid, where it is referred to as $\underline D_3$, it is distinct from the semismall decomposition itself.  In particular, the present article does not make use of deletion of elements.}. This basis, which we call the \(\alpha\)-chain basis, is a slight variation of the nested monomial basis of Backman--Eur--Simpson~\cite[Corollary 3.3.3 and Theorem 3.3.8]{BES}.

\subsection{Acknowledgements}
The author is thankful to Chris Eur and Connor Simpson for early collaboration in 2018--2019 during which we calculated some examples of the Hodge--Riemann forms for permutahedral classes in both the Feichtner--Yuzvinsky and nested monomial bases.  The author was supported by a Simons Gift \#854037 and an NSF Grant (DMS2246967), and acknowledges support from OpenAI for the ChatGPT for Academic
Researchers program. 

\subsection{AI Disclosure}
The author began this work by proposing the ample classes in question (see Definition~\ref{def:weights}) to OpenAI's Codex running GPT 5.6 Sol Pro. The author asked GPT to systematically generate Gram matrices for powers of this ample class in the nested monomial basis~\cite[Corollary 3.3.3]{BES}, use the Dragon Hall--Rado theorem~\cite[Theorem 5.2.4]{BES} to calculate intersection numbers, and search for a nice decomposition of these matrices when $s$ is small which would make their inertias discernible.  
Eventually, after computing many examples of these matrices for various matroids, GPT made an important and subtle observation: rather than calculating these matrices in the nested monomial basis, it was better to use a closely related monomial basis implicit in the $\alpha$-decomposition~\cite[Theorem 1.8]{BHMPW}, which we call the $\alpha$-chain basis.  We briefly describe these two bases here (see also Definition~\ref{def:chain} and Proposition~\ref{prop:chain-basis}).  

For a nonempty flat $F$, let $x_F$ be the corresponding FY generator, and let $h_F$ be the corresponding simplicial generator.  The nested monomial basis and the \(\alpha\)-chain basis consist,
respectively, of the following monomials, as the chain of flats
\(\varnothing=F_0<F_1<\cdots<F_p=E\) and the exponents vary over the
stated ranges:
\[
\begin{aligned}
\text{nested monomials:}\quad&
\left(\prod_{i=1}^{p-1}h_{F_i}^{j_i+1}\right)h_E^{j_p}, \text{\,\,and}
\\
\text{\(\alpha\)-chain monomials:}\quad&
\left(\prod_{i=1}^{p-1}x_{F_i}h_{F_i}^{j_i}\right)h_E^{j_p}.
\end{aligned}
\]
Here
\[
0\le j_i\le \operatorname{rk}(F_i)
             -\operatorname{rk}(F_{i-1})-2
\quad (i<p),
\qquad
0\le j_p\le \operatorname{rk}(E)
             -\operatorname{rk}(F_{p-1})-1.
\]

Once this change of basis had been obtained, GPT quickly discovered the limiting form for rescaled Gram matrices along with a proof of this limit. 
 The author then had GPT produce a Lean certificate of the proof.\footnote{The Lean certificate obtained previously does not directly apply to the proof presented here which is modified from an earlier version.}  Afterwards, the author guided GPT through generating a draft of this article, and made several subsequent rounds of revisions for improving the mathematical arguments as well as the presentation.  In particular, the proof presented in \Cref{sec:limits} is quite far from the original argument provided by GPT.  Only the title, abstract, and Section 1 were written by the author without substantial AI assistance.  Finally, we note that during the editing process, the author switched from GPT 5.6 Sol to GPT 6 Astra.

\subsection{Outline of article}

We begin in Section~\ref{sec:statement} by reviewing Chow rings of matroids and several relevant constructions.  In Subsections~\ref{subsec:ample-family} and~\ref{subsec:permutahedral-family} we introduce the distinguished family of ample classes studied in this article and state our main results. Next, we recall the constructions of the pullback and Gysin maps and the pertinent results concerning these maps.  We then conclude this section by introducing the $\alpha$-chain basis which will be used for the main calculation in Section~\ref{sec:limits}, and explain how to unify this basis with previous constructions of Feichtner--Yuzvinsky and Backman--Eur--Simpson.  We elucidate how the $\alpha$-chain basis arises naturally from the \(\alpha\)-decomposition of BHMPW, and use this basis to give an alternate derivation of the $\alpha$-decomposition which avoids the semismall decomposition.   

Section~\ref{sec:limits} contains the proofs of the main results of the article.  We expand $L^{d-2k}(s)$ in products of simplicial generators.  We then rescale the $\alpha$-chain basis generators in degree $k$ and calculate their product with terms in $L^{d-2k}(s)$. We show that certain distinguished terms have intersection number $(-1)^{p-1}$ and all other terms vanish in the limit, either due to zero intersection number or nontrivial contribution of some $s$-factor which tends to zero.  We explain how the same limit holds for the permutahedral classes.   These results show that the rescaled Gram matrix \(G^k(s)\) converges to a direct sum of Gram matrices of Hodge--Riemann forms for certain products of projective spaces.  This implies that, for $s$ sufficiently small, the signature of \(Q_{L(s)}^k\) agrees with the signature of the limiting form.  In Section~\ref{sec:worked-example} we present an explicit example.

In Section~\ref{sec:signature} we establish the HR relations for $L(s)$ and use the standard \emph{1-to-all} argument to extend them to all ample classes.  This argument is what we have referred to in the introduction as the second inductive aspect of McMullen's double induction as adapted to matroids by \cite{AHK}.  In Section~\ref{sec:dependencies} we compare our proof with previous proofs in the literature.

We note that experts, particularly those well-versed in pullback and Gysin maps, can skip to Sections~\ref{subsec:ample-family}, \ref{subsec:permutahedral-family}, \ref{sec:chains}, and \ref{sec:limits} where the most original material is contained.
\subsection{Guide to notation}

The following table collects the notation used repeatedly in the proof.
Each object is defined at the indicated location. Ambient-matroid labels
are omitted when no confusion will arise.

\begingroup
\renewcommand{\arraystretch}{1.18}
\begin{longtable}{@{}>{\raggedright\arraybackslash}p{.24\textwidth}>{\raggedright\arraybackslash}p{.55\textwidth}>{\raggedright\arraybackslash}p{.15\textwidth}@{}}
\toprule
Notation & Meaning & Location\\
\midrule
\(M,E,r,d\) & Matroid, ground set, rank, and Chow top degree \(d=r-1\) & Def.~\ref{def:FY-ring}\\
\(\cl_M,F\vee G\) & Closure operator and join of flats, \(F\vee G=\cl_M(F\cup G)\) & Def.~\ref{def:matroids}\\
\(M|F,M/F\) & Restriction to \(F\) and contraction by \(F\) & Def.~\ref{def:matroids}\\
\(A^\bullet(M),x_F\) & FY Chow ring and its generators, including \(x_E\) & Def.~\ref{def:FY-ring}\\
\(\alpha_M,h_F\) & \(\alpha_M=-x_E=h_E\);
 \(h_F=-\sum_{G\geq F}x_G\) & \eqref{eq:old-1-2}, \eqref{eq:old-1-5}\\
\(\Sigma(M),\mathbf1_G\) & Fine Bergman fan with lineality retained; indicator vector of \(G\) & p.~\pageref{not:bergman-fan}\\
\(\operatorname{PP}(\Sigma(M))\), \(\xi_G\) & Piecewise-polynomial ring and the piecewise-linear representative of \(x_G\) & p.~\pageref{not:bergman-fan}\\
\(\Sigma_{\mathrm{br}}\) & Braid fan \(\Sigma(U_{|E|,E})\), with lineality retained & p.~\pageref{not:braid-fan}\\
\(\deg_M\) & Degree map on \(A^{r-1}(M)\), normalized by \(\deg_M(h_E^{r-1})=1\) & Def.~\ref{def:degree-map}\\
\(|a|\) & Graded degree of a homogeneous class \(a\) & p.~\pageref{not:graded-degree}\\
\(Q_L^k,P_L^k\) & Hodge--Riemann form on \(A^k\) and its primitive subspace & Def.~\ref{def:kahler-package}\\
\(K_M,\overline K_M\) & Combinatorial ample and nef cones & p.~\pageref{not:ample-cones}\\
\(\lambda_F(M),L(s)\) & Exponents decreasing along inclusions, and the ample family & Def.~\ref{def:weights}\\
\(\Delta_S,\Pi(s),L^\Pi(s)\) & Coordinate simplex, permutahedron, and restricted Chow class; \(\Pi(s)=\Pi(v(s))\), \(L^\Pi(s)=L_M^{\Pi(v(s))}\), and \(n=|E|\) & Def.~\ref{def:perm-family}\\
\(v(s)\) & Vertex with coordinates \(v_i(s)=-s^{i-1}(1+s)^{n-i}\) & Prop.~\ref{prop:perm-orbit}\\
\(\beta_M\) & \(\sum_{\varnothing\ne G\leq E}x_G\) & \eqref{eq:old-2-5}\\
\(\tau_F,\operatorname{Star}_F\Sigma(M)\) & Cone \(\R\mathbf1_E+\R_{\geq0}\mathbf1_F\) and its star with lineality retained & Def.~\ref{def:fan-stars}\\
\(\varphi_F,\psi_F\) & Pullback to \(A(M|F)\otimes A(M/F)\), and degree-one Gysin map back & Defs.~\ref{def:pullback}, \ref{def:Gysin}\\
\(S(M),\widetilde P\) & Polynomial ring in the FY generators before imposing relations; the chosen polynomial lift from the two minors & p.~\pageref{not:polynomial-lifting}\\
\(b_{\mathcal F}(\mathbf j),p\) & \(\alpha\)-chain monomial; \(p\) counts the nonempty flats, including \(F_p=E\) & Def.~\ref{def:chain}\\
\(H_\alpha,J_\alpha,D_F\) & \(\alpha\)-subspaces and the summands of the \(\alpha\)-decomposition & Def.~\ref{def:alpha-subspaces}\\
\(\mathcal F\) & Admissible flag \(\varnothing=F_0<\cdots<F_p=E\); there are \(p-1\) nonempty proper flats & Def.~\ref{def:admissible-flag}\\
\(f_i,d_i\) & \(f_i=\rk(F_i)\); \(d_i=f_i-f_{i-1}-2\) for \(i<p\), and \(d_p=f_p-f_{p-1}-1\) & \eqref{eq:block-endpoint}\\
\(j_i\) & Exponent in \(x_{F_i}h_{F_i}^{j_i}\) for \(i<p\), and the power of \(h_E\) for \(i=p\) & Def.~\ref{def:chain}\\
\(V_{\mathcal F}\) & Span of the \(\alpha\)-chain basis monomials \(b_{\mathcal F}(\mathbf j)\) indexed by \(\mathcal F\) & Def.~\ref{def:chain-algebra}\\
\(B_{\mathcal F},\eta_i\) & Chow ring \(\bigotimes_{i=1}^{p}\R[\eta_i]/(\eta_i^{d_i+1})\) of \(\prod_i\mathbb P^{d_i}\); \(\eta_i\) is the \(i\)-th hyperplane class & Def.~\ref{def:chain-algebra}\\
\(\underline b,T_{\mathcal F}\) & \(\underline b=\prod_i\eta_i^{j_i}\); \(T_{\mathcal F}(\underline b)=b_{\mathcal F}(\mathbf j)\), increasing degree by \(p-1\) & Prop.~\ref{prop:chain-dimensions}\\
\(\sigma_M(b),\lambda_M(P)\) & Rescaling exponent in \(\widetilde b(s)=s^{\sigma_M(b)}b\); for \(P=\prod_\ell h_{H_\ell}\), \(\lambda_M(P)=\sum_\ell\lambda_{H_\ell}\) & \eqref{eq:top-down-weights}\\
\(\omega_{\mathcal F}\) & Sum \(\sum_{i=1}^{p}\lambda_{F_i}d_i\); the scalar factor \(s^{-\omega_{\mathcal F}/2}\) in \eqref{eq:old-4-3} depends only on the chain & Def.~\ref{def:rescaled-basis}\\
\(\widetilde b(s)\) & Rescaled \(\alpha\)-chain monomial \(s^{\sigma_M(b)}b\) & \eqref{eq:old-4-3}\\
\(m,P,D\) & \(m=d-2k\), \(P=h_{H_1}\cdots h_{H_m}\), and \(D=\deg_M(bb'P)\) for degree-\(k\) monomials \(b,b'\) & p.~\pageref{not:monomial-contributions}\\
\(\delta(b,b',P)\) & \(\lambda_M(P)+\sigma_M(b)+\sigma_M(b')\), the exponent of \(s\) multiplying \(\deg_M(bb'P)\) after basis rescaling & p.~\pageref{not:monomial-contributions}\\
\(G^k(s)\) & Gram matrix of \(Q_{L(s)}^k\) in the degree-\(k\) basis \(\{\widetilde b(s)\}\) & Def.~\ref{def:rescaled-gram}\\
\(\Lambda_{\mathcal F}\) & Class \(\sum_{i=1}^{p}\eta_i\) in \(B_{\mathcal F}^1\) & \eqref{eq:old-4-4}\\
\(G_0,\ldots,G_{l+1}\) & Union of \(\mathcal F,\mathcal F'\), when it is a chain; \(G_0=\varnothing\), \(G_{l+1}=E\) & p.~\pageref{not:weighted-counts}\\
\(\nu_Z(G),\nu(G)\) & Number of factors of the specified product \(Z\) indexed by flats contained in \(G\), counted with multiplicity; abbreviated when \(Z=bb'P\) & p.~\pageref{not:weighted-counts}\\
\(\rho_i,\rho_i'\) & Ranks of the largest flats of the two chains contained in \(G_i\), including the empty flat & p.~\pageref{not:weighted-counts}\\
\(\widehat H\) & Smallest member containing \(H\) of the fixed chain formed from the two indexing chains & p.~\pageref{not:weighted-counts}\\
\(q_i\) & Required multiplicity \(d_i-j_i-j_i'\) at \(F_i\), including \(F_p=E\) & \eqref{eq:required-multiplicities}\\
\(P_0(b,b'),P_0\) & Distinguished product \(\prod_i h_{F_i}^{q_i}\), defined when \(\mathcal F=\mathcal F'\) and all \(q_i\geq0\) & \eqref{eq:surviving-monomial}\\
\(\Delta_j(B),\Delta_j(M)\) & Differences \(\dim B^j-\dim B^{j-1}\) and \(\dim A^j(M)-\dim A^{j-1}(M)\) & \eqref{eq:old-5-1}; Prop.~\ref{prop:global-inertia}\\
\(\In(Q),\operatorname{sign}(Q)\) & Eigenvalue counts \((n_+,n_-,n_0)\), and \(n_+-n_-\) & Def.~\ref{def:inertia}\\
\bottomrule
\end{longtable}
\endgroup

\section{Preliminaries and main results}\label{sec:statement}

\subsection{Matroids and their Chow rings}

\begin{definition}[Matroids and minors]\label{def:matroids}
A matroid \(M\) on a finite set \(E\) may be specified by a rank function
\(
 \rk_M:2^E\longrightarrow \mathbb Z_{\geq 0}
\)
satisfying \(\rk_M(\varnothing)=0\), monotonicity, submodularity, and
\(\rk_M(S)\leq |S|\).  Its closure operator is
\[
 \cl_M(S)=
 \{e\in E:\rk_M(S\cup\{e\})=\rk_M(S)\}.
\]
A subset \(F\) is a \emph{flat} if \(F=\cl_M(F)\).  The matroid is
\emph{loopless} if \(\cl_M(\varnothing)=\varnothing\).  The flats form a
lattice: their meet is intersection and their join is
\[
 F\vee G=\cl_M(F\cup G).
\]
The top flat is denoted by \(E\).  The restriction \(M|F\) has rank
function \(S\mapsto\rk_M(S)\) for \(S\subseteq F\), while the contraction
\(M/F\) has rank function
\[
 \rk_{M/F}(S)=\rk_M(S\cup F)-\rk_M(F).
\]
Thus, if \(M\) has rank \(r\) and \(F\) has rank \(f\), then \(M|F\)
has rank \(f\), and \(M/F\) has rank \(r-f\).
\end{definition}

Feichtner and Yuzvinsky introduced Chow rings of matroids \cite{FY} as an extension of the cohomology rings of De Concini and Procesi's wonderful compactifications of projectivized
hyperplane arrangement complements~\cite{DCP} to potentially nonrealizable matroids.

\begin{definition}[The Chow ring and the alpha class]\label{def:FY-ring}
Let \(M\) be loopless of rank \(r\geq1\), and put \(d=r-1\). We work
over \(\R\) and use the Feichtner--Yuzvinsky presentation
\cite[Definition 3]{FY}:\footnote{For simplicity, we work with the maximal building set,
consisting of all nonempty flats.
We expect the arguments to extend to arbitrary building sets;
see \Cref{rem:building-sets}.}
\begin{equation}\label{eq:old-1-1}
 A^\bullet(M)=
 \frac{\R[x_F:\varnothing\neq F\subseteq E\text{ is a flat}]}
 {I+J},
\end{equation}
where every \(x_F\) has degree one,
\[
 I
 =\langle x_Fx_G:F\text{ and }G\text{ are incomparable}\rangle,
\]
and
\[
 J
 =\left\langle
 \sum_{A\subseteq F\subseteq E}x_F
 : A\text{ is a rank-one flat of }M
 \right\rangle.
\]
Equivalently, the linear relations are
\(\sum_{e\in F\subseteq E}x_F=0\) for \(e\in E\), since the flats
containing \(e\) are exactly those containing \(\cl_M(e)\).  We call the classes \(x_F\) the \emph{boundary generators}.
All summation indices here and below denote flats unless otherwise
specified. 
Define
\begin{equation}\label{eq:old-1-2}
 \alpha_M=-x_E=
 \sum_{e\in F\subsetneq E}x_F,
\end{equation}
where the last equality follows from the linear relations and is
independent of \(e\).
We use the same presentation for every restriction and
contraction. We write generators as \(x_G\) (and, below, \(h_G\))
without ambient-matroid labels when the ring is specified by the
context. Identical flat labels in different rings do not identify
the corresponding classes.
\end{definition}

\phantomsection\label{not:bergman-fan}
For the geometry, write \(\mathbf1_G\in\R^E\) for the indicator of
\(G\). We use the fine Bergman fan \cite{AK} with its lineality space
\(\R\mathbf1_E\) retained:
\[
 \Sigma(M)=\left\{
 \R\mathbf1_E+\sum_{G\in\mathcal G}\R_{\geq0}\mathbf1_G:
 \mathcal G\text{ a chain of proper nonempty flats}
 \right\}.
\]
The empty chain gives the common lineality space \(\R\mathbf1_E\).
A piecewise-polynomial function on this fan is a function whose
restriction to each cone is a polynomial on its linear span. Write
\(\operatorname{PP}(\Sigma(M))\) for their graded ring, and let
\(\langle(\R^E)^*\rangle\) be the ideal generated by restrictions
of global linear functions on \(\R^E\).

On a cone indexed by \(\mathcal G\), every vector has a unique expression
\[
 v=t\mathbf1_E+\sum_{G\in\mathcal G}a_G\mathbf1_G,
 \qquad t\in\R,\quad a_G\geq0.
\]
Define piecewise-linear functions \(\xi_G\) by
\(\xi_E(v)=t\), by \(\xi_G(v)=a_G\) for \(G\in\mathcal G\),
and by zero for every other proper flat. These definitions agree on
intersections of cones.

\begin{lemma}[Piecewise-polynomial realization; cf. {\cite{Billera}, \cite[Section 5.2]{AHK}}]\label{lem:FY-functions}
The assignment \(x_G\mapsto[\xi_G]\) identifies \(A^\bullet(M)\) with
\[
 \operatorname{PP}(\Sigma(M))/\langle(\R^E)^*\rangle.
\]
The same identification holds for every loopless minor.
\end{lemma}

Our \(x_G\) denotes the FY generator called \(z_G\) in
\cite[Remark 2.2.5]{BES}.

\phantomsection\label{not:graded-degree}
For a homogeneous element \(a\), write \(|a|\) for its graded degree.

\subsection{The simplicial classes}

\begin{definition}[Simplicial generators {\cite{BES}}]
For every nonempty flat \(F\), including the top flat, define
\begin{equation}\label{eq:old-1-5}
 h_F=-\sum_{F\leq G\leq E}x_G
 =\alpha_M-\sum_{F\leq G<E}x_G.
\end{equation}
We call the classes \(h_F\) the simplicial generators.
\end{definition}

For realizable matroids, these generators occur with the opposite sign
in \cite[Section 3]{Yuz}.
A presentation by quadratic relations among the simplicial generators
is given in \cite[Theorem 5.3]{LLPP}.

By a monomial in the generators \(x_F\) and \(h_F\) we mean a
specified product, viewed as a class in \(A(M)\). Its exponents
refer to that product, not to an arbitrary representative of the class.

\begin{lemma}\label{lem:extreme-h}
One has \(h_E=\alpha_M\), and \(h_F=0\) whenever \(\rk(F)=1\).
\end{lemma}
\begin{proof}
The first assertion is \(h_E=-x_E=\alpha_M\). If \(F\) has rank one,
the sum defining \(-h_F\) is one of the FY linear relations in \eqref{eq:old-1-1}.
\end{proof}

\begin{definition}[Admissible flags]\label{def:admissible-flag}
A flag
\(\mathcal F=(\varnothing=F_0<F_1<\cdots<F_p=E)\)
is \emph{admissible} if
\(\rk(F_i)-\rk(F_{i-1})\geq2\) for \(1\leq i<p\).
There is no additional condition on the last rank gap, which is at least
one. Set
\begin{equation}\label{eq:block-endpoint}
 f_i=\rk(F_i),\qquad
 d_i=\begin{cases}
 f_i-f_{i-1}-2,&1\leq i<p,\\
 f_p-f_{p-1}-1,&i=p.
 \end{cases}
\end{equation}
Thus \(f_0=0\), \(f_p=r\), and every \(d_i\) is nonnegative.
\end{definition}

The local degree calculation preceding Definition~\ref{def:chain-algebra}
explains the distinction between $d_p$ and $d_i$ for $i<p$.

\begin{proposition}[Nested monomial basis {\cite[Corollary 1]{FY}, \cite[Corollary 3.3.3]{BES}}]
\label{thm:nested-basis}
For any loopless matroid \(M\), a basis of \(A(M)\) consists of the monomials
\begin{equation}\label{eq:old-3-4}
 \prod_{i=1}^{p}h_{F_i}^{b_i},\qquad
 \begin{cases}
 1\leq b_i<f_i-f_{i-1},&i<p,\\
 0\leq b_p<f_p-f_{p-1},&i=p,
 \end{cases}
\end{equation}
where \(\mathcal F=(\varnothing=F_0<F_1<\cdots<F_p=E)\) ranges over
admissible flags and \(f_i=\rk_M(F_i)\).
\end{proposition}

The top flat is always included in the indexing flag, with exponent
possibly zero. The choice \(\mathcal F=(\varnothing,E)\) and \(b_1=0\)
gives \(1\). We use this basis in each minor as well.

\begin{corollary}\label{prop:degree-map}
The ring \(A(M)\) vanishes above degree \(d=r-1\), and
\[
 A^d(M)=\R h_E^d.
\]
\end{corollary}
\begin{proof}
For a nested basis monomial, the exponent bounds in
Proposition~\ref{thm:nested-basis} give
\[
 \sum_{i=1}^{p}b_i\leq\sum_{i=1}^{p}(f_i-f_{i-1}-1)=r-p\leq r-1.
\]
Equality with \(r-1\) forces \(p=1\) and \(b_1=r-1\).
Thus, for \(r>1\), the only basis monomial of degree \(d\) is
\(h_E^d\). For \(r=1\), the basis consists of \(1=h_E^0\).
\end{proof}

\begin{definition}[Degree map]\label{def:degree-map}
The degree map is the linear isomorphism
\begin{equation}\label{eq:old-1-3}
 \deg_M:A^d(M)\longrightarrow\R
\end{equation}
determined by
\begin{equation}\label{eq:old-1-7}
 \deg_M(h_E^d)=\deg_M(\alpha_M^d)=1,
\end{equation}
where the equality uses \(h_E=\alpha_M\).
We use the same normalization for every loopless positive-rank minor.
\end{definition}

We will use the following result without proof.

\begin{proposition}[Principal truncation {\cite[Proposition 3.1.5 and Theorem 3.2.3]{BES}}]
\label{prop:principal-truncation}
Let \(H\) be a flat of a loopless matroid \(M\), with \(\rk_M(H)\geq2\).
The \emph{principal truncation} \(T_H(M)\) has bases
\[
 \{B\setminus\{e\}: B\text{ is a basis of }M,\ e\in B\cap H\}.
\]
It is loopless of rank \(\rk(M)-1\), and its flats are flats of \(M\).
Let \(\iota^*:A(M)\to A(T_H(M))\) be the map induced by restriction of Bergman fans.
For every \(a\in A^{\rk(M)-2}(M)\),
\begin{equation}\label{eq:principal-truncation-degree}
 \deg_M(h_Ha)=\deg_{T_H(M)}(\iota^*a).
\end{equation}
On boundary generators, \(\iota^*(x_G)=x_G\) if \(G\) remains a
flat, and \(\iota^*(x_G)=0\) otherwise. If \(G\) remains a flat,
then \(\iota^*(h_G)=h_G\) as well.
\end{proposition}

\subsection{The K\"ahler package}

\begin{definition}[\textbf{The K\"ahler package}]\label{def:kahler-package}
Let \(A=\bigoplus_{j=0}^{d}A^j\) be a finite-dimensional commutative
graded \(\R\)-algebra with unit, \(A^0=\R\), and \(A^d\neq0\).
Multiplication is commutative without
degree-dependent signs, and we set \(A^j=0\) for \(j<0\) or \(j>d\).
Fix a linear map \(\deg:A^d\to\R\) and a nonempty convex cone
\(K\subseteq A^1\). For \(L\in A^1\) and \(0\leq2k\leq d\),
define the symmetric bilinear form
\begin{equation}\label{eq:old-1-8}
 Q_L^k(a,b)=(-1)^k\deg\bigl(abL^{d-2k}\bigr),
 \qquad a,b\in A^k,
\end{equation}
and the primitive subspace
\begin{equation}\label{eq:old-1-9}
 P_L^k=
 \ker\!\left(
 L^{d-2k+1}:A^k\longrightarrow A^{d-k+1}
 \right).
\end{equation}
The three properties are:
\begin{enumerate}[label={},leftmargin=3em]
\item[\textup{\textbf{(PD)}}] \textup{\textbf{Poincar\'e duality.}}
For every \(0\leq q\leq d\), the pairing
\[
 A^q\times A^{d-q}\longrightarrow\R,\qquad
 (a,b)\longmapsto\deg(ab),
\]
is perfect.
\item[\textup{\textbf{(HL)}}] \textup{\textbf{Hard Lefschetz.}}
For every \(L\in K\) and \(0\leq2k\leq d\), multiplication by \(L^{d-2k}\) gives
an isomorphism
\begin{equation}\label{eq:old-1-10}
 L^{d-2k}:A^k\longrightarrow A^{d-k}.
\end{equation}
\item[\textup{\textbf{(HR)}}] \textup{\textbf{Hodge--Riemann.}}
For every \(L\in K\) and \(0\leq2k\leq d\), the restriction of \(Q_L^k\) to
\(P_L^k\) is positive definite.
\end{enumerate}
We say that \((A,\deg,K)\) satisfies the \emph{K\"ahler package}
if all three properties hold; see \cite[Definitions 7.1, 7.3, and 7.4]{AHK}.
In particular, \textup{(PD)} in degree
zero implies that \(\deg:A^d\to\R\) is an isomorphism.
\end{definition}

\subsection{The ample cone}\label{subsec:ampleness}

We use convexity in the sense of \cite[Definitions 4.1--4.2]{AHK},
with lineality retained, for defining combinatorial ample classes. A piecewise-linear function \(\ell\) on
\(\Sigma(M)\) is \emph{convex}, respectively \emph{strictly convex},
if for every cone \(\sigma\) there is a linear function \(m_\sigma\)
on \(\R^E\) such that \(\ell-m_\sigma\) vanishes on \(\sigma\) and
\[
 (\ell-m_\sigma)(\mathbf1_G)\geq0,
 \qquad\text{respectively }(\ell-m_\sigma)(\mathbf1_G)>0,
\]
for every nonempty proper flat \(G\) for which
\(\sigma+\R_{\geq0}\mathbf1_G\) is a cone of \(\Sigma(M)\)
strictly containing \(\sigma\).
\phantomsection\label{not:ample-cones}
The \emph{combinatorial ample cone} and \emph{combinatorial nef cone} are
\[
\begin{aligned}
 K_M&=\{[\ell]\in A^1(M):\ell\text{ is strictly convex on }\Sigma(M)\},\\
 \overline{K}_M&=\{[\ell]\in A^1(M):\ell\text{ is convex on }\Sigma(M)\}.
\end{aligned}
\]
Here classes are taken modulo restrictions to \(\Sigma(M)\) of linear functions on \(\mathbb R^E\).   We call their
elements \emph{ample} and \emph{nef}, respectively.
The cone \(K_M\) is nonempty, open, and convex, and the nef cone is
its closure \cite[Proposition 4.5]{AHK}, justifying the notation
\(\overline{K}_M\).

\phantomsection\label{not:braid-fan}
Write \(\Sigma_{\mathrm{br}}=\Sigma(U_{|E|,E})\) for the full braid
fan in \(\R^E\), with its lineality space \(\R\mathbf1_E\) retained. For a function
\(c:2^E\to\R\) with \(c(\varnothing)=0\), consider the divisor class
\[
 \sum_{\varnothing\neq S\subseteq E}c(S)x_S^{\mathrm{br}}.
\]
Here \(x_S^{\mathrm{br}}\) denotes a generator of the Boolean FY ring,
including its top generator.
Lemma~\ref{lem:FY-functions} identifies this class with the class of
the piecewise-linear interpolation of \(c\) on the braid fan.

Submodularity is the condition
\[
 c(A)+c(B)\geq c(A\cup B)+c(A\cap B),
\]
and strict submodularity requires strict inequality for incomparable
\(A,B\). These are the convex and strictly convex support functions
on the braid fan, with linearity along \(\R\mathbf1_E\).
Restriction from the braid fan preserves convexity and strict convexity
\cite[Proposition 4.4(1)]{AHK}. Thus the classes obtained by restricting
submodular, respectively strictly submodular, functions on \(2^E\)
form natural subcones of \(\overline{K}_M\), respectively \(K_M\).

\begin{lemma}[{\cite[Section 3.2]{BES}}]\label{lem:nef}
Every simplicial class \(h_F\) is nef. It is the restriction to
\(\Sigma(M)\) of the divisor class of the negative standard simplex
\(\operatorname{conv}\{-\mathbf e_i:i\in F\}\), where the
\(\mathbf e_i\) are the coordinate vectors in the dual space.
\end{lemma}
\begin{proof}
Let \(F\subseteq E\) be nonempty. Define \(c_F\) on subsets of
\(E\) by
\[
 c_F(S)=
 \begin{cases}
  -1,&F\subseteq S,\\
  0,&F\nsubseteq S.
 \end{cases}
\]
For \(S\ne\varnothing\), this is the coefficient at
\(x_S^{\mathrm{br}}\) of the divisor of the negative standard simplex.
Indeed, \(\langle-\mathbf e_i,\mathbf1_S\rangle\) is \(-1\)
when \(i\in S\) and zero otherwise. If \(F\subseteq S\), all
vertices have value \(-1\); otherwise at least one vertex has
value zero and none has positive value. These give the stated
support values. In particular, \(c_F(\varnothing)=0\).
For any \(A,B\subseteq E\),
\[
\begin{aligned}
 c_F(A)+c_F(B)-c_F(A\cup B)-c_F(A\cap B)
 &=-\mathbf1_{F\subseteq A}-\mathbf1_{F\subseteq B}\\
 &\quad+\mathbf1_{F\subseteq A\cup B}+\mathbf1_{F\subseteq A\cap B}\geq0.
\end{aligned}
\]
The right-hand expression is one when \(F\subseteq A\cup B\) but \(F\) is contained in neither
\(A\) nor \(B\), and zero otherwise. Consequently \(c_F\) is
submodular, and its FY class is
\begin{equation}\label{eq:old-1-16}
 \sum_{\varnothing\neq S\subseteq E}c_F(S)x_S^{\mathrm{br}}
 =-\sum_{F\subseteq S\subseteq E}x_S^{\mathrm{br}}
 =h_F^{\mathrm{br}}.
\end{equation}
This includes the top coefficient \(c_F(E)=-1\).
Restriction to the matroid fan gives
\[
 -\sum_{\substack{G\text{ a flat}\\F\subseteq G\leq E}}x_G
 =h_{\cl_M(F)},
\]
since a flat contains \(F\) exactly when it contains \(\cl_M(F)\).
For a flat \(F\), this is \(h_F\), proving both nefness and the
asserted divisor description.
\end{proof}

This is the negative-simplex interpretation of
\cite[Section 3.2]{BES}; the corresponding simplex classes on the
braid fan were studied in \cite[Section 6]{Postnikov}.

The following is the main result of \cite{AHK}.

\begin{theorem}[Adiprasito--Huh--Katz {\cite[Theorems 6.19 and 8.8]{AHK}}]\label{thm:kahler-package}\label{thm:PD}
Let \(M\) be a loopless matroid of positive rank and set
\(d=\rk(M)-1\). The triple
\((A(M),\deg_M,K_M)\) satisfies the K\"ahler package.
\end{theorem}

Of these three properties, only Poincar\'e duality is used as an
input in this paper, and we recall that this can be proven in a noninductive way, e.g. as in
\cite[Theorem 4.2.1 and Corollary 4.2.2]{BES}.
The argument in this paper gives a new proof of Hard Lefschetz and the Hodge--Riemann
relations for Chow rings of matroids.

\subsection{An ample family}\label{subsec:ample-family}

\begin{definition}[The ample family]\label{def:weights}
Choose real numbers \(\lambda_F(M)\), indexed by the flats of \(M\), such that
\begin{equation}\label{eq:old-1-11}
 \lambda_E(M)=0,\qquad
 H\subsetneq G\ \Longrightarrow\ \lambda_H(M)>\lambda_G(M).
\end{equation}
Write \(\lambda_F=\lambda_F(M)\) when the matroid is fixed.
In particular, \(\lambda_F>0\) for every proper flat \(F\).
For \(r\geq2\), define
\begin{equation}\label{eq:old-1-12}
 L(s)=
 \sum_{\varnothing<F\leq E}s^{\lambda_F}h_F
 =h_E+
 \sum_{\varnothing<F<E}
 s^{\lambda_F}h_F,\qquad s>0.
\end{equation}
The matroid and the exponents are fixed.  We will eventually let \(s\) tend to zero.
\end{definition}

\begin{remark}\label{rem:weight-examples}
Two natural choices satisfying \eqref{eq:old-1-11} are
\[
 \lambda_F(M)=\rk(M)-\rk_M(F),\qquad
 \lambda_F(M)=|E|-|F|.
\]
For either choice, \(L(s)\) is invariant under matroid automorphisms.
The proof below does not require
any prescribed rate of growth beyond the strict inequalities.
\end{remark}

\begin{remark}
For \(\lambda_F=|E|-|F|\), the Boolean class \(L(s)\) is the class
of the permutahedron \(\Pi(s)\) of Definition~\ref{def:perm-family}.
For a general matroid, \(L(s)\) need not equal the restricted class
\(L^\Pi(s)\), because non-flat subsets also contribute to the latter.
Nevertheless, we demonstrate that their Gram matrices have the same limit under the
basis rescaling of Theorem~\ref{thm:matrix-limit}; see
Corollary~\ref{cor:perm-limit}.
\end{remark}

\begin{remark}\label{rem:positive-coefficients}
One may more generally take
\[
 L_{\mathbf u}(s)=\sum_{\varnothing<F\leq E}u_Fs^{\lambda_F}h_F,
 \qquad u_F>0.
\]
At \(s=1\), this allows any class in the open simplicial cone of
\cite[Lemma 6.2.3]{BES}; as \(s\to0^+\), the class approaches
\(u_Eh_E\). The proof of Proposition~\ref{prop:ample} applies with
these positive coefficients. The termwise proof of
Theorem~\ref{thm:matrix-limit} is unchanged: each contribution is
multiplied by the product of its fixed coefficients \(u_F\).
The limiting class on the corresponding product of projective spaces
is then \(\sum_i u_{F_i}\eta_i\). We set all \(u_F=1\) below.
\end{remark}

\begin{proposition}[Ampleness of the family]\label{prop:ample}
Assume \(r\geq2\). For every \(s>0\), the rank-two part of
\(L(s)\),
\[
 \sum_{\rk(F)=2}s^{\lambda_F}h_F
\]
is ample. The remaining summands of $L(s)$ are nef, hence \(L(s)\)
is ample as well.
\end{proposition}
\begin{proof}
We exhibit a strictly submodular function representing the rank-two part.
For each rank-two flat
\(F\), let
\[
 m_F=\#\{\{i,j\}\subseteq E:\cl_M\{i,j\}=F\}.
\]
The number \(m_F\) is positive because \(F\) contains a basis of size
two. Give every independent pair the positive weight
\[
 q_{ij}=
 \frac{s^{\lambda_{\cl_M\{i,j\}}}}
 {m_{\cl_M\{i,j\}}},
\]
and give every dependent pair any positive weight. The function
\[
 a(S)=-\sum_{\{i,j\}\subseteq S}q_{ij}
\]
satisfies
\begin{equation}\label{eq:old-1-17}
 a(A)+a(B)-a(A\cup B)-a(A\cap B)
 =\sum_{\substack{i\in A\setminus B\\j\in B\setminus A}}q_{ij}>0
\end{equation}
for every incomparable \(A,B\). Its FY divisor class is directly
\begin{equation}\label{eq:old-1-18}
\begin{aligned}
 \sum_{\varnothing\neq S\subseteq E}a(S)x_S^{\mathrm{br}}
 &=-\sum_{i<j}q_{ij}\sum_{\{i,j\}\subseteq S\subseteq E}
          x_S^{\mathrm{br}}\\
 &=\sum_{i<j}q_{ij}h_{\{i,j\}}^{\mathrm{br}}.
\end{aligned}
\end{equation}
Its restriction to \(A^1(M)\) is
\begin{equation}\label{eq:old-1-19}
 \sum_{\rk(F)=2}s^{\lambda_F}h_F,
\end{equation}
because the terms from dependent pairs restrict to rank-one simplicial
classes and vanish. Thus \eqref{eq:old-1-19} is ample. The difference between
\(L(s)\) and \eqref{eq:old-1-19} is a nonnegative combination of nef
classes. A strictly submodular function plus a submodular function is
strictly submodular, proving ampleness for every \(s>0\).
\end{proof}

\begin{theorem}[Limit of the Hodge--Riemann forms]\label{thm:matrix-limit}
Let \(M\) be a loopless matroid of rank \(r\geq2\), set \(d=r-1\),
and fix exponents satisfying \eqref{eq:old-1-11}.
There is a homogeneous basis of \(A(M)\)
and a diagonal rescaling of its elements by powers of \(s\) such that,
for every \(0\leq2k\leq d\), the Gram matrix of
\(Q_{L(s)}^k\) in this rescaled basis converges as
\(s\to0^+\) to a block diagonal matrix.

Its blocks are indexed by admissible flags \(\mathcal F\),
\[
 \varnothing=F_0<F_1<\cdots<F_p=E,
\]
where \(p-1\leq k\) is the number of nonempty proper flats.
The block for such a chain is the Gram matrix, in the monomial basis
in the hyperplane classes,
of the signed degree-\((k-p+1)\) Hodge--Riemann form on the Chow ring of
\[
 \prod_{i=1}^{p}\mathbb P^{d_i},
\]
for the ample class
\[
 \Lambda_{\mathcal F}=\sum_{i=1}^{p}\eta_i.
\]
Here the \(\eta_i\) are the hyperplane classes of the factors.
\end{theorem}

The matroid basis used for \(Q_{L(s)}^k\) consists of the $\alpha$-chain monomials
\(b_{\mathcal F}(\mathbf j)\) of Definition~\ref{def:chain};
Proposition~\ref{prop:chain-basis} proves that they form a basis.
Their diagonal rescaling is defined in \eqref{eq:old-4-3}.
Proposition~\ref{prop:block-limit} proves the theorem by giving the
entrywise limit in these bases.

\begin{definition}[Inertia and signature]\label{def:inertia}
The \emph{inertia} of a real symmetric form \(Q\) is the triple
\(\In(Q)=(n_+(Q),n_-(Q),n_0(Q))\) of its numbers of positive,
negative, and zero eigenvalues in any Gram matrix.
Its \emph{signature} is
\(\operatorname{sign}(Q)=n_+(Q)-n_-(Q)\).
\end{definition}

\begin{theorem}[Sylvester's law of inertia]
Let \(A\) be a real symmetric \(n\times n\) matrix, and let
\(p,q,z\) be its numbers of positive, negative, and zero
eigenvalues, counted with multiplicity. For every invertible
real \(n\times n\) matrix \(S\),
\[
 \operatorname{In}(S^{\mathsf T}AS)
 =\operatorname{In}(A)=(p,q,z).
\]

Thus the inertia and signature of a real symmetric bilinear
form are independent of the basis used to represent it.
\end{theorem}

The block-signature calculation in Section~\ref{subsec:product-forms}
gives the following consequence.

\begin{corollary}[Hodge--Riemann for the ample family]\label{thm:main}
Let \(M\) be a loopless matroid of rank \(r\geq2\), fix exponents
satisfying \eqref{eq:old-1-11}.  There is a number
\[
 s_0=s_0(M,\lambda)>0
\]
such that, whenever \(0<s<s_0\), the ample class \(L(s)\)
satisfies Hard Lefschetz and the Hodge--Riemann relations in every degree
\(k\) with \(0\leq2k\leq r-1\).
\end{corollary}

\subsection{A permutahedral family}\label{subsec:permutahedral-family}

\begin{definition}[A family of permutahedra]\label{def:perm-family}
Put \(n=|E|\), and for a nonempty subset \(S\subseteq E\), let
\(\Delta_S=\operatorname{conv}\{\mathbf e_i:i\in S\}\),
where the \(\mathbf e_i\) are the coordinate vectors.
For \(s>0\), define the Minkowski sum
\begin{equation}\label{eq:perm-polytope}
 \Pi(s)=\sum_{\varnothing\ne S\subseteq E}
            s^{n-|S|}(-\Delta_S).
\end{equation}
Let \(L^{\Pi}(s)\) be the restriction of its support function
to the Bergman fan, viewed as a Chow class. These abbreviate
\(\Pi(v(s))\) and \(L_M^{\Pi(v(s))}\) from the abstract;
Proposition~\ref{prop:perm-orbit} gives the coordinates of \(v(s)\).
Lemma~\ref{lem:nef} gives
\begin{equation}\label{eq:perm-class}
 L^{\Pi}(s)=
 \sum_{\varnothing\ne S\subseteq E}
          s^{n-|S|}h_{\cl_M(S)}.
\end{equation}
Subsets of rank one contribute zero to
\eqref{eq:perm-class} by Lemma~\ref{lem:extreme-h}.
\end{definition}

\begin{corollary}[Permutahedral specialization]
\label{cor:perm-HR}
For \(M\) a loopless matroid of rank at least two, take \(\lambda_F=|E|-|F|\) in the basis rescaling of
Theorem~\ref{thm:matrix-limit}. The degree-wise Gram matrices for
\(L^{\Pi}(s)\) converge, as \(s\to0^+\), to the block diagonal
matrices described there, with the class on each product of projective
spaces given by
\[
 \Lambda_{\mathcal F}=\eta_1+\cdots+\eta_p.
\]
Consequently, \(L^{\Pi}(s)\) satisfies Hard Lefschetz
and Hodge--Riemann in every degree for all sufficiently small positive \(s\).
\end{corollary}

The class in \eqref{eq:perm-class} need not equal
\(\sum_F s^{n-|F|}h_F\): non-flat subsets also contribute.
Corollary~\ref{cor:perm-limit} identifies its rescaled matrix limit.
The proof of Corollary~\ref{cor:perm-HR} is given in
Section~\ref{subsec:product-forms}.

\begin{proposition}[Vertex coordinates]\label{prop:perm-orbit}
After identifying \(E\) with \([n]\), set
\[
 v_i(s)=-s^{i-1}(1+s)^{n-i}\qquad(1\leq i\leq n).
\]
The vertices of \(\Pi(s)\) are precisely the coordinate permutations of
\(v(s)\). In particular,
\[
 \Pi(s)=\operatorname{conv}\{\pi v(s):\pi\in S_n\},
\]
where \(S_n\) acts by permuting coordinates, and
\[
 v_{i+1}(s)-v_i(s)=s^{i-1}(1+s)^{n-i-1}>0
 \qquad(1\leq i<n).
\]
Thus \(\Pi(s)=\Pi(v(s))\) and \(L^{\Pi}(s)=L_M^{\Pi(v(s))}\)
in the notation of the abstract.
\end{proposition}
\begin{proof}
Fix \(z\in\R^n\) with \(z_1<\cdots<z_n\). We first compute the
vertex of \(\Pi(s)\) maximizing \(x\mapsto\langle z,x\rangle\).
At a vertex \(-\mathbf e_i\) of \(-\Delta_S\), this functional
has value \(-z_i\). Its unique maximum occurs at \(-\mathbf e_i\)
exactly when \(i\in S\) and all other elements of \(S\) are larger
than \(i\). Such a summand contributes \(-s^{n-|S|}\) to the
\(i\)-th coordinate of the maximizing vertex of \(\Pi(s)\).
For \(|S|=q+1\), there are \(\binom{n-i}{q}\) such subsets.
Thus that coordinate is
\[
 -\sum_{q=0}^{n-i}\binom{n-i}{q}s^{n-1-q}
 =-s^{i-1}(1+s)^{n-i}=v_i(s).
\]
The coefficients in \eqref{eq:perm-polytope} depend only on \(|S|\),
so \(\Pi(s)\) is invariant under coordinate permutations. Applying the
same calculation to every ordering of the coordinates of \(z\)
gives all coordinate permutations of \(v(s)\) as vertices.
These are all the vertices: a linear functional uniquely maximizing at
any given vertex can be perturbed to have distinct coordinates while
retaining that unique maximum. Finally, subtracting the expressions
for \(v_i(s)\) and \(v_{i+1}(s)\) gives the displayed positive difference.
\end{proof}

\begin{remark}\label{rem:perm-ampleness}
The normal fan of \(\Pi(s)\) is the braid fan $\Sigma_{\mathrm{br}}=\Sigma(U_{|E|,E})$.
For \(\lambda_F=n-|F|\), the difference \(L^{\Pi}(s)-L(s)\)
is a nonnegative combination of simplicial classes, contributed by
the non-flat subsets in \eqref{eq:perm-class}.
Ampleness of \(L^{\Pi}(s)\) therefore follows from
Proposition~\ref{prop:ample} and Lemma~\ref{lem:nef}.
\end{remark}

\begin{remark}
The classes \(L^{\Pi}(s)\) define normal complexes for \(\Sigma(M)\):
by symmetry, the permutahedra \(\Pi(s)\) give normal complexes for the
braid fan with the standard inner product, and normal complexes restrict
to subfans; see~\cite{NR} and \cite[Remark 21]{BDNPP}.
\end{remark}

\begin{figure}[!ht]
\centering
\includegraphics[width=.92\textwidth]{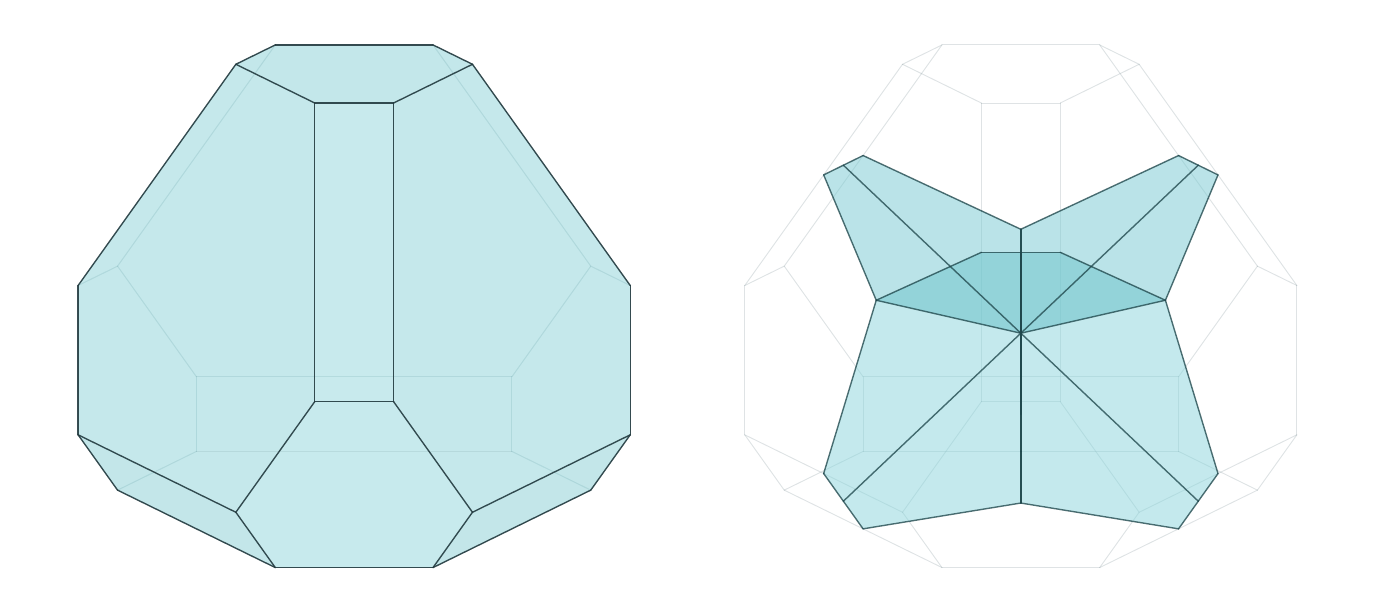}
\caption{The centered permutahedron \(\Pi(1)\) and its normal complex for \(U_{3,4}\).}
\label{fig:permutahedral-normal-complex}
\end{figure}

\begin{remark}
For sufficiently small \(s>0\), the polytope \(\Pi(s)\) is, up to
translation and positive scaling, an omnitruncation of the reflected
standard simplex: it is obtained by successive shallow truncations
at vertices, edges, and higher-dimensional proper faces.
The relevant construction is in
\cite[Lemma 3.10 and the proof of Proposition 5.13]{BC}.
For \(\varnothing\subsetneq I\subsetneq E\), the deep
truncation of \(-\Delta_E\) along the face
\(-\Delta_I\) is \(-\Delta_{E\setminus I}\), whose coefficient
in the resulting sum is \(s^{|I|}\). These coefficients tend to zero relative
to the coefficient \(1\) of \(-\Delta_E\), and
\(s^{|J|}/s^{|I|}\to0\) whenever \(I\subsetneq J\).
They therefore satisfy the hypotheses of that construction for small
\(s\).
\end{remark}

\subsection{Local pullback and Gysin formulas}\label{sec:local}

Fix a loopless matroid \(M\) and a nonempty proper flat \(F\).
We define the pullback of Chow classes from \(A(M)\) to
\(A(M|F)\otimes A(M/F)\), identified with the Chow ring of the
star at \(F\). We compute this map on the simplicial and boundary
generators, then define the degree-one Gysin map from
\(A(M|F)\otimes A(M/F)\) to \(A(M)\).

\begin{definition}[Stars with lineality retained]\label{def:fan-stars}
For \(\tau_F=\R\mathbf1_{E}+\R_{\geq0}\mathbf1_F\), set
\[
 \operatorname{Star}_F\Sigma(M)
 =\{\sigma+\R\mathbf1_F:\sigma\in\Sigma(M),\ \tau_F\subseteq\sigma\}.
\]
The common lineality is
\(\R\mathbf1_{E}+\R\mathbf1_F\); no quotient is taken.
\end{definition}

\begin{lemma}[Local product of fans; cf. {\cite[Proposition 3.5(1)]{AHK}}]\label{lem:fan-stars}
Coordinate splitting identifies
\(\operatorname{Star}_F\Sigma(M)\) with
\(\Sigma(M|F)\times\Sigma(M/F)\), retaining lineality in both factors.
\end{lemma}
\begin{proof}
Split \(\R^{E}=\R^F\oplus\R^{E\setminus F}\).
The lineality space splits as
\(\R\mathbf1_F\oplus\R\mathbf1_{E\setminus F}\).
For \(G<F\), the vector \(\mathbf1_G\) lies in the first
factor. For \(G>F\), subtracting \(\mathbf1_F\) gives
\(\mathbf1_{G\setminus F}\) in the second. Thus chains through \(F\)
correspond precisely to pairs of chains in the two minors. The
coordinate splitting and subtraction are integral and identify all cones.
\end{proof}

For any loopless positive-rank matroid \(M\) and \(e\in E\), define
\begin{equation}\label{eq:old-2-5}
 \beta_M=\sum_{\varnothing\ne G\leq E}x_G
 =\sum_{\substack{\varnothing\ne G<E\\e\notin G}}x_G
 \quad\text{in }A^1(M).
\end{equation}
  The second equality follows from the FY relation
\(\sum_{G\ni e}x_G=0\) in \(A^1(M)\); the first sum is independent
of \(e\).  This class $\beta_M$ was introduced in Huh--Katz as the tropicalization of the reciprocal hyperplane class \cite[Section~6]{HK}.

\begin{definition}[Pullback to the star]\label{def:pullback}
Let \(f\in\operatorname{PP}(\Sigma(M))\), and let \([f]\in A(M)\)
be its class under Lemma~\ref{lem:FY-functions}. For each cone
\(\sigma\) containing \(\tau_F\), let \(f_\sigma\) be the unique
polynomial on \(\Span(\sigma)\) whose restriction to \(\sigma\)
is \(f|_\sigma\). On \(\sigma+\R\mathbf1_F\), prescribe the
function \(f_\sigma|_{\sigma+\R\mathbf1_F}\).
These restrictions define a piecewise-polynomial function on
\(\operatorname{Star}_F\Sigma(M)\), as verified in the next proposition.
Take its class in
\[
 \operatorname{PP}(\operatorname{Star}_F\Sigma(M))
       /\langle(\R^E)^*\rangle,
\]
where the ideal is generated by restrictions of global linear functions
on \(\R^E\). Lemma~\ref{lem:fan-stars} and the product formula
\cite[Section 5.2(3)]{AHK} identify this quotient with
\(A(M|F)\otimes A(M/F)\). Define \(\varphi_F([f])\) to be the
image of that class under this identification:
\begin{equation}\label{eq:old-2-1}
 \varphi_F:A(M)\longrightarrow A(M|F)\otimes A(M/F).
\end{equation}
This is the star pullback of \cite[Sections 4.1 and 5.2]{AHK},
expressed with lineality retained. The next proposition verifies
that the prescription is well-defined and computes its values.
\end{definition}

\begin{proposition}[Pullback formulas {\cite[Section 4.1.1]{Coron},
\cite[Proposition 2.24]{BHMPW}}]\label{prop:pullback}
\label{lem:simplicial-pullback}
The restrictions \(f_\sigma|_{\sigma+\R\mathbf1_F}\) in
Definition~\ref{def:pullback} agree on pairwise intersections of the
cones \(\sigma+\R\mathbf1_F\), where \(\sigma\in\Sigma(M)\)
contains \(\tau_F\). Their Chow class depends only on \([f]\in A(M)\).
The map \(\varphi_F\) of Definition~\ref{def:pullback} is a graded
algebra homomorphism.
For every nonempty flat \(H\) of \(M\),
\begin{equation}\label{eq:old-2-10}
 \varphi_F(h_H)=
 \begin{cases}
  h_H\otimes1,&H\subseteq F,\\
  1\otimes h_{(F\vee H)/F},&H\nsubseteq F.
 \end{cases}
\end{equation}
Here \(h_F=\alpha_{M|F}=-x_F\) in \(A(M|F)\), while
\(h_{E/F}=\alpha_{M/F}\) in \(A(M/F)\).
In boundary generators the same map is
\begin{equation}\label{eq:old-2-3}
 \varphi_F(x_G)=
 \begin{cases}
  0,&G\text{ incomparable with }F,\\
  x_G\otimes1,&G<F,\\
  1\otimes x_{G/F},&F<G\leq E,
 \end{cases}\qquad(G\ne F),
\end{equation}
and
\begin{equation}\label{eq:old-2-4}
 \begin{aligned}
 \varphi_F(x_F)&=-\alpha_{M|F}\otimes1-1\otimes\beta_{M/F},\\
 \varphi_F(\alpha_M)&=1\otimes\alpha_{M/F},\qquad
 \varphi_F(\beta_M)=\beta_{M|F}\otimes1.
 \end{aligned}
\end{equation}
\end{proposition}
\begin{proof}
\emph{Well-definedness.}
For cones \(\sigma,\sigma'\) containing \(\tau_F\),
\[
 (\sigma+\R\mathbf1_F)\cap(\sigma'+\R\mathbf1_F)
 =(\sigma\cap\sigma')+\R\mathbf1_F.
\]
Indeed, if \(w\) lies in the left-hand side, then
\(w+t\mathbf1_F\in\sigma\cap\sigma'\) for all sufficiently
large \(t\); the reverse inclusion is immediate.
The polynomials \(f_\sigma\) and \(f_{\sigma'}\) agree on
\(\sigma\cap\sigma'\), hence on its linear span. They therefore
agree on the enlarged intersection. This proves that the prescribed
pieces form a piecewise-polynomial function on the star.
Polynomial extension preserves addition, multiplication, and degree,
and sends each global linear function to the same global linear
function. It consequently descends modulo the ideals generated by
global linear functions. Lemmas~\ref{lem:FY-functions}
and~\ref{lem:fan-stars}, together with the product formula
\cite[Section 5.2(3)]{AHK}, identify the target quotient with
\(A(M|F)\otimes A(M/F)\).

\emph{Divisor coefficients on the two minors.}
Choose a representative
\[
 D=\sum_{\varnothing<G\leq E}c(G)x_G.
\]
The representing function \(\sum_G c(G)\xi_G\) has value
\(c(G)\) at \(\mathbf1_G\), including \(G=E\).
For a nonempty flat \(H\leq F\), its indicator lies in the
restriction coordinates, so the restriction coefficient is
\(c(H)\). This includes the top flat \(F\) of \(M|F\).

A flat \(K\) of \(M/F\) lifts to the flat \(G=F\cup K\) of
\(M\). Extend its indicator by zero on \(F\); in \(\R^E\) this gives
\[
 \mathbf1_K=\mathbf1_G-\mathbf1_F.
\]
Since \(F\leq G\), a cone of \(\Sigma(M)\) contains both
\(\mathbf1_F\) and \(\mathbf1_G\). The representing function
is linear on that cone, and its linear extension to the cone's
span has value \(c(G)-c(F)\) at this difference. Thus the
contraction coefficient at a nonempty flat \(K=G/F\) is
\(c(G)-c(F)\), including \(G=E\). The empty contraction flat
lifts to \(F\); its indicator is zero, and the same calculation
gives \(c(F)-c(F)=0\). No generator indexed by the empty flat
is required.

On each product cone, the indicators of its indexing proper flats,
together with \(\mathbf1_{E\setminus F}\) and \(\mathbf1_F\), span its
linear span. The values just computed therefore determine the extended
linear function.
Consequently,
\[
 \varphi_F(D)
 =\left(\sum_{\varnothing<H\leq F}c(H)x_H\right)\otimes1
  +1\otimes\left(\sum_{F<G\leq E}(c(G)-c(F))x_{G/F}\right).
\]

\emph{Simplicial generators.}
For \(D=h_H\), its coefficient at \(x_G\) is \(-1\) if
\(H\subseteq G\), and zero otherwise. If \(H\subseteq F\),
then \(c(F)=-1\) and \(c(G)=-1\) for every \(G>F\), so all
contraction coefficients vanish. The restriction contribution is
\[
 -\sum_{H\leq J\leq F}x_J=h_H\quad\text{in }A(M|F).
\]
If \(H\nsubseteq F\), all restriction coefficients, including
\(c(F)\), vanish. For \(G>F\), the contraction coefficient is
\(-1\) exactly when \(H\subseteq G\), or equivalently when
\(F\vee H\subseteq G\). The contraction contribution is therefore
\[
 -\sum_{F\vee H\leq G\leq E}x_{G/F}
 =h_{(F\vee H)/F}\quad\text{in }A(M/F).
\]
This proves \eqref{eq:old-2-10}.

\emph{Boundary generators.}
For \(D=x_G\), the coefficient at \(G\) is one and all other
coefficients are zero. If \(G<F\), the only nonzero coefficient
on the two minors is the restriction coefficient at \(G\).
If \(G>F\), including \(G=E\), it is the contraction coefficient
at \(G/F\). If \(G\) is incomparable with \(F\), every
coefficient on both minors is zero. These three cases prove
\eqref{eq:old-2-3}.

For \(D=x_F\), the restriction coefficient is one at the top
flat \(F\) and zero elsewhere. In the contraction, \(c(F)=1\)
and \(c(G)=0\) for every \(G>F\), so every nonempty flat has
coefficient \(0-1=-1\). Hence
\[
 \varphi_F(x_F)
 =x_F\otimes1-1\otimes\left(\sum_{F<G\leq E}x_{G/F}\right)
 =-\alpha_{M|F}\otimes1-1\otimes\beta_{M/F}.
\]
Since \(\alpha_M=-x_{E}\), its image is
\(1\otimes\alpha_{M/F}\). Summing the boundary formulas gives
\[
 \begin{aligned}
 \varphi_F(\beta_M)
 &=\left(\sum_{\varnothing\ne H<F}x_H\right)\otimes1
   +x_F\otimes1-1\otimes\beta_{M/F}
   +1\otimes\sum_{\varnothing\ne K\le E(M/F)}x_K\\
 &=\beta_{M|F}\otimes1.
 \end{aligned}
\]
This proves the remaining identities in \eqref{eq:old-2-4}.
\end{proof}

The simplicial formula is the maximal-building-set case of
\cite[Section 4.1.1, immediately before Lemma 4.2]{Coron}.
Coron's generators are \(h_H=\sum_{G\geq H}x_G\), the negatives
of ours; changing signs in both source and target leaves the
displayed formula unchanged.

The ambient divisor \(x_F\in A^1(M)\) and the top restriction
generator \(x_F=-\alpha_{M|F}\in A^1(M|F)\) are different classes.
For a complex realization of \(M\), let \(X\) be the wonderful compactification of its projectivized arrangement complement, and let \(D_F\subset X\) be the boundary divisor indexed by \(F\).   Restricting its class
gives \(\varphi_F(x_F)=c_1(\mathcal O_X(D_F)|_{D_F})=c_1(N_{D_F/X})\).
Thus \eqref{eq:old-2-4} identifies the first Chern class of the normal
bundle as minus the hyperplane class on the restriction factor and
minus the reciprocal hyperplane class on the contraction factor.
The algebraic calculation does not require a realization.

We next define the Gysin map, which goes in the opposite direction to the pullback map and increases degree by one. For a wonderful compactification $X$, it is the pushforward along the inclusion \(D_F\hookrightarrow X\).  In the alternate, but closely related, context of toric geometry, for a general unimodular fan, pushforward from an invariant divisor regards a
cycle on that divisor as the same cycle in the ambient toric variety
\cite[Section 2.6]{BHMPW}. For Chow rings of matroids, we give the formula for the Gysin map in the FY presentation.

\phantomsection\label{not:polynomial-lifting}
Write \(S(M)\) for the polynomial ring in the FY generators \(x_G\),
before imposing the Chow-ring relations, and use the same notation
for the two minors $S(M|F)$ and $S(M/F)$. With \(F\) fixed, for
\(P\in S(M|F)\otimes S(M/F)\) let \(\widetilde P\in S(M)\)
be obtained by lifting its variables to \(S(M)\) according to
\[
 \begin{aligned}
 1\otimes x_{G/F}&\longmapsto x_G\qquad(F<G\leq E),\\
 x_H\otimes1&\longmapsto x_H\qquad(\varnothing<H<F),\\
 x_F\otimes1&\longmapsto\sum_{F\leq G\leq E}x_G=-h_F.
 \end{aligned}
\]
These assignments define an \(\R\)-algebra homomorphism
\[
 S(M|F)\otimes S(M/F)\longrightarrow S(M),
 \qquad P\longmapsto\widetilde P.
\]
This lifting need not induce a map between the corresponding Chow rings:
a polynomial representing zero in \(A(M|F)\otimes A(M/F)\) can lift
to a nonzero class in \(A(M)\).
The Gysin map defined below, by contrast, is a linear map that raises
degree by one, not an algebra homomorphism.
Write \([P]\) and \([\widetilde P]\) for the
corresponding classes in \(A(M|F)\otimes A(M/F)\) and \(A(M)\), respectively.

\begin{definition}[Gysin map]\label{def:Gysin}
The Gysin map is the degree-one linear map
\begin{equation}\label{eq:old-2-2}
 \psi_F:A(M|F)\otimes A(M/F)\longrightarrow A^{\bullet+1}(M),
 \qquad \psi_F([P])=x_F[\widetilde P].
\end{equation}
In particular, \(\psi_F(1\otimes1)=x_F\).

Equivalently, on products of simplicial generators,
\begin{equation}\label{eq:old-2-6}
 \psi_F\left(\prod_j h_{H_j}^{c_j}
              \otimes\prod_i h_{G_i/F}^{b_i}\right)
 =x_F\prod_i h_{G_i}^{b_i}\prod_j h_{H_j}^{c_j}.
\end{equation}
Here \(F<G_i\leq E\), \(\varnothing<H_j\leq F\), and all exponents
are nonnegative integers; no chain condition is imposed.
\end{definition}

To compare the two formulas, observe that the chosen lifts give
\[
 \begin{aligned}
 1\otimes h_{G/F}&\longmapsto h_G
 && (F<G\leq E),\\
 h_H\otimes1&\longmapsto
 -\sum_{H\leq J<F}x_J-\sum_{F\leq J\leq E}x_J
 && (\varnothing<H\leq F).
 \end{aligned}
\]
Multiplying the second image by \(x_F\), we obtain
\[
 -x_F\left(\sum_{H\leq J<F}x_J+\sum_{F\leq J\leq E}x_J\right)
 =-x_F\sum_{H\leq J\leq E}x_J
 =x_Fh_H.
\]
The first equality adds only terms \(x_Fx_J\) with \(J\) incomparable
with \(F\), which vanish. These identities and the multiplicativity
of \(P\mapsto\widetilde P\) give the formula on products of simplicial generators.

Different polynomials can represent the same Chow class. The next lemma
shows that multiplication by \(x_F\) makes the rule independent of
the representative \(P\).

\begin{lemma}[Well-definedness of the Gysin map]\label{lem:gysin-well-defined}
The rule in Definition~\ref{def:Gysin} is independent of the polynomial
representatives and defines a linear map of degree one.
\end{lemma}
\begin{proof}
We check that the lift of each defining relation of either minor becomes
zero in \(A(M)\) after multiplication by \(x_F\).

The lifts of the incomparability relations vanish in \(A(M)\):
incomparable contraction flats lift to incomparable flats of \(M\),
as do incomparable restriction flats, which are necessarily proper
in \(F\).
For a linear relation of \(M/F\), take \(e\notin F\).
After lifting the variables in this relation to \(A(M)\) and
multiplying by \(x_F\), we obtain
\[
 x_F\sum_{\substack{G>F\\e\in G}}x_G
 =x_F\sum_{G\ni e}x_G=0.
\]
For the first equality, any added flat \(G\) contains \(e\) but
does not strictly contain \(F\). It cannot be contained in \(F\),
since \(e\notin F\), so it is incomparable with \(F\) and
\(x_Fx_G=0\). The second equality is the FY linear relation in
\(A(M)\).
For \(e\in F\), the FY linear relation in \(A(M|F)\) is
\[
 \sum_{\substack{H\leq F\\e\in H}}x_H=0.
\]
Lifting the variables in the sum to \(A(M)\) and multiplying by
\(x_F\) gives
\[
 x_F\left(\sum_{\substack{H<F\\e\in H}}x_H+
                         \sum_{G\geq F}x_G\right)
 =x_F\sum_{G\ni e}x_G=0.
\]
Here the parenthesized sum contains exactly the flats containing
\(e\) that are comparable with \(F\). Every added flat is therefore
incomparable with \(F\), so the first equality again uses
\(x_Fx_G=0\); the second uses the FY linear relation.
Thus multiplication by \(x_F\) annihilates the lift of every defining
relation, and hence the lift of every element of the ideal
they generate. The assignment \([P]\mapsto x_F[\widetilde P]\) is
therefore well-defined. The lifting \(P\mapsto\widetilde P\) preserves degree, and
multiplication by \(x_F\) raises it by one.
\end{proof}

Under the star identification, \(\psi_F\) is the multiplication
map \(x_F\cdot-\) used in \cite[Section 7.3, before Proposition 7.13]{AHK}.
The boundary-generator formula is given in
\cite[Proposition 2.25]{BHMPW}.

\begin{remark}
The FY relation forces the image of the top generator of \(A(M|F)\),
once the images of its proper boundary generators are specified.
Fix \(e\in F\). In \(A(M|F)\),
\[
 x_F=-\sum_{\substack{H<F\\e\in H}}x_H.
\]
Since \(\psi_F(x_H\otimes1)=x_Fx_H\) for \(\varnothing<H<F\),
linearity gives
\[
 \psi_F(x_F\otimes1)
 =-x_F\sum_{\substack{H<F\\e\in H}}x_H.
\]
Meanwhile, the ambient FY relation gives
\[
 0=x_F\sum_{G\ni e}x_G
 =x_F\sum_{\substack{H<F\\e\in H}}x_H
  +x_F\sum_{G\geq F}x_G.
\]
The omitted terms vanish: a flat containing \(e\) but neither
contained in nor containing \(F\) is incomparable with \(F\).
Consequently,
\[
 \psi_F(x_F\otimes1)
 =x_F\sum_{G\geq F}x_G=-x_Fh_F.
\]
\end{remark}

\begin{proposition}[Gysin identities {\cite[Proposition 2.25 and Remark 2.26]{BHMPW}}]
\label{prop:local-maps}
The map in Definition~\ref{def:Gysin} satisfies the following identities.

\emph{The projection formula:} for \(a\in A(M)\) and
\(z\in A(M|F)\otimes A(M/F)\),
\begin{equation}\label{eq:old-2-7}
 \psi_F(\varphi_F(a)z)=a\psi_F(z).
\end{equation}

\emph{The self-intersection formula:} for
\(z\in A(M|F)\otimes A(M/F)\),
\begin{equation}\label{eq:gysin-self-intersection}
 \varphi_F\psi_F(z)=\varphi_F(x_F)z.
\end{equation}

For \(z\in(A(M|F)\otimes A(M/F))^{r-2}\),
\begin{equation}\label{eq:old-2-8}
 \deg_M\psi_F(z)=(\deg_{M|F}\otimes\deg_{M/F})(z).
\end{equation}
Writing \(f=\rk(F)\), the domain of the tensor-product degree is
\[
 (A(M|F)\otimes A(M/F))^{r-2}
 =A^{f-1}(M|F)\otimes A^{r-f-1}(M/F).
\]
On this space it is the product of the two degree maps.
\end{proposition}
\begin{proof}
\emph{The projection formula.}
Write \(z=[P]\), where \(P\in S(M|F)\otimes S(M/F)\).
We first prove
\[
 \psi_F(\varphi_F(x_G)z)=x_G\psi_F(z)
\]
for every ambient generator \(x_G\).
Choose the following polynomial representative \(Q\) of
\(\varphi_F(x_G)\):
\[
 Q=
 \begin{cases}
  x_G\otimes1,&G<F,\\
  1\otimes x_{G/F},&G>F,\\
  x_F\otimes1-1\otimes\displaystyle\sum_{J>F}x_{J/F},&G=F,\\
  0,&G\text{ incomparable with }F.
 \end{cases}
\]
For \(G<F\) or \(G>F\), the lifting rules give
\(\widetilde Q=x_G\). For \(G=F\), they give
\[
 \widetilde Q
 =\sum_{J\geq F}x_J-\sum_{J>F}x_J=x_F.
\]
For incomparable \(G\), we have \(\widetilde Q=0\) and
\(x_Fx_G=0\). Thus, in every case,
\[
 x_F[\widetilde Q]=x_Fx_G\qquad\text{in }A(M).
\]
Now \(QP\) represents \(\varphi_F(x_G)z\). Since lifting is
multiplicative on the polynomial rings,
\[
 \begin{aligned}
 \psi_F(\varphi_F(x_G)z)
 &=\psi_F([QP])\\
 &=x_F[\widetilde{QP}]\\
 &=x_F[\widetilde Q][\widetilde P]\\
 &=x_Gx_F[\widetilde P]\\
 &=x_G\psi_F(z).
 \end{aligned}
\]
This identity holds for every \(z\), so repeated application proves
the projection formula when \(a\) is a product of generators.
Linearity in \(a\) then proves \eqref{eq:old-2-7} for every
\(a\in A(M)\).

\emph{The self-intersection formula.}
Again write \(z=[P]\). We first prove
\[
 \varphi_F([\widetilde P])=[P].
\]
Since polynomial lifting and pullback are algebra homomorphisms,
it suffices to check this identity on the polynomial generators.
For the contraction variables and the proper restriction variables,
respectively, the pullback formulas give
\[
 \varphi_F(x_G)=1\otimes x_{G/F}\quad(G>F),
 \qquad
 \varphi_F(x_H)=x_H\otimes1\quad(H<F).
\]
These are precisely the variables whose chosen lifts are \(x_G\)
and \(x_H\).
The remaining variable \(x_F\otimes1\) lifts to
\(\sum_{J\geq F}x_J\). Its pullback is
\[
 \begin{aligned}
 \varphi_F\left(\sum_{J\geq F}x_J\right)
 &=\varphi_F(x_F)+\sum_{J>F}\varphi_F(x_J)\\
 &=x_F\otimes1-1\otimes\beta_{M/F}
   +1\otimes\sum_{J>F}x_{J/F}\\
 &=x_F\otimes1,
 \end{aligned}
\]
where the last equality uses
\(\beta_{M/F}=\sum_{J>F}x_{J/F}\).
This proves the required identity for every \(P\). Therefore,
\[
 \begin{aligned}
 \varphi_F\psi_F(z)
 &=\varphi_F\bigl(x_F[\widetilde P]\bigr)\\
 &=\varphi_F(x_F)\,\varphi_F([\widetilde P])\\
 &=\varphi_F(x_F)z,
 \end{aligned}
\]
which is \eqref{eq:gysin-self-intersection}.

\emph{The degree formula.}
The top-degree description in
Corollary~\ref{prop:degree-map} shows that the domain of the
tensor-product degree is spanned by
\[
 z_0=h_F^{f-1}\otimes h_{E/F}^{r-f-1}.
\]
Its tensor-product degree is one by Definition~\ref{def:degree-map}.
Formula \eqref{eq:old-2-6} gives
\[
 \psi_F(z_0)=x_Fh_F^{f-1}h_E^{r-f-1}.
\]
Starting with \(M\), perform \(r-f-1\) principal truncations at
\(E\), then \(f-1\) at \(F\), and call the resulting matroid \(N\).
After the first group of truncations, the rank is \(f+1\) and
\(F\) remains a flat of rank \(f\); after the second,
\(N\) has rank two and \(F\) is a rank-one flat. All these
matroids are loopless; see \cite[Proposition 3.1.5 and Lemma 3.3.9(1)]{BES}.
Successive applications of Proposition~\ref{prop:principal-truncation} give
\[
 \deg_M(x_Fh_F^{f-1}h_E^{r-f-1})=\deg_N(x_F).
\]
For \(e\in F\), the only flats of \(N\) containing \(e\) are
\(F\) and \(E\). The FY linear relation is therefore
\(x_F+x_E=0\), so \(x_F=h_E\) in \(A^1(N)\). Hence
\(\deg_N(x_F)=1\) by Definition~\ref{def:degree-map}.
Both sides of \eqref{eq:old-2-8} are therefore one on \(z_0\),
and linearity proves the degree identity.
\end{proof}

The pullback formulas show that \(\varphi_F\) is surjective.
Give \(A(M|F)\otimes A(M/F)\) the \(A(M)\)-module structure
\[
 a\cdot z=\varphi_F(a)z.
\]
The projection formula says that \(\psi_F\) is an \(A(M)\)-module
homomorphism. It is the unique such homomorphism sending \(1\) to
\(x_F\), as in
\cite[Proposition 2.25]{BHMPW}.

Indeed, let \(\eta\) be another \(A(M)\)-module homomorphism with
\(\eta(1)=x_F\). Given \(z\in A(M|F)\otimes A(M/F)\),
surjectivity provides \(a\in A(M)\) with
\(z=\varphi_F(a)=a\cdot1\). Then
\[
 \eta(z)=\eta(a\cdot1)=a\eta(1)=ax_F=\psi_F(z).
\]
Thus \(\eta=\psi_F\).

\begin{corollary}[Injectivity of the Gysin map
{\cite[Proposition 2.27]{BHMPW}}]\label{cor:gysin-injective}
The map \(\psi_F\) is injective, its image is \(x_FA(M)\), and
\(\ker\varphi_F=\operatorname{ann}(x_F)\).
\end{corollary}
\begin{proof}
If a nonzero homogeneous class \(z\) satisfied \(\psi_F(z)=0\),
Poincar\'e duality in the two minor rings would give a class \(w\) of complementary
degree with
\[
 (\deg_{M|F}\otimes\deg_{M/F})(zw)\ne0.
\]
Choose a homogeneous \(a\in A(M)\) with \(\varphi_F(a)=w\).
The projection and degree formulas would then give
\[
 0=\deg_M(a\psi_F(z))
  =(\deg_{M|F}\otimes\deg_{M/F})(zw),
\]
a contradiction. This proves injectivity degree by degree.
Surjectivity of \(\varphi_F\) and
\(\psi_F\varphi_F(a)=x_Fa\) give the image statement and,
using injectivity, the kernel statement.
\end{proof}

\subsection{The \texorpdfstring{\(\alpha\)}{alpha}-decomposition and the \texorpdfstring{\(\alpha\)}{alpha}-chain basis}\label{sec:chains}

In \cite[Remark 1.9]{BHMPW}, Braden--Huh--Matherne--Proudfoot--Wang note the existence of a monomial basis, obtained by iterating their decomposition $\underline{D}_3$ (which we call the $\alpha$-decomposition), that differs from the monomial bases of Feichtner--Yuzvinsky and Backman--Eur--Simpson. We explicitly describe this basis, which we call the $\alpha$-chain basis. We cannot simply import it from \cite{BHMPW}: there it is obtained from the $\alpha$-decomposition, whose proof uses a dimension count coming from the semismall decomposition \cite[Proposition~5.3]{BHMPW}, and we have taken care in this article to avoid any use of single-element deletions. Instead, we rederive the basis using the Feichtner--Yuzvinsky Gr\"obner basis, which also unifies it with the Feichtner--Yuzvinsky standard monomial basis and the Backman--Eur--Simpson nested monomial basis. The $\alpha$-chain basis will play a central role in Section~\ref{sec:limits}. We conclude the section by using it to give a new proof of the $\alpha$-decomposition, showing that the latter does not depend on the semismall decomposition in an essential way.

\begin{definition}[\(\alpha\)-chain monomials]\label{def:chain}
Fix an admissible flag
\[
 \varnothing=F_0<F_1<\cdots<F_p=E,\qquad
 \mathcal F=(F_0,F_1,\ldots,F_p).
\]
Recall the conventions of \eqref{eq:block-endpoint}:
\[
 f_i=\rk(F_i),\qquad
 d_i=\begin{cases}
 f_i-f_{i-1}-2,&1\leq i<p,\\
 f_p-f_{p-1}-1,&i=p.
 \end{cases}
\]
For each tuple \(\mathbf j=(j_1,\ldots,j_p)\) of integers
satisfying \(0\le j_i\le d_i\) for every \(i\), define
\begin{equation}\label{eq:uniform-chain-basis}
 b_{\mathcal F}(\mathbf j)
 =\left(\prod_{i=1}^{p-1}x_{F_i}h_{F_i}^{j_i}\right)h_E^{j_p}.
\end{equation}
\end{definition}

\begin{proposition}[The \(\alpha\)-chain basis]\label{prop:chain-basis}
As \(\mathcal F\) ranges over the admissible chains in Definition~\ref{def:chain}
and \(\mathbf j\) ranges over the allowed tuples for each chain,
the monomials \(b_{\mathcal F}(\mathbf j)\) form a graded
basis of \(A(M)\).

\end{proposition}

\Cref{prop:chain-basis} will follow directly as a special case of the mixed monomial basis in \Cref{lem:mixed-basis}.

Choose a total order on the boundary variables with \(x_F\succ x_G\)
when \(\rk(F)<\rk(G)\), and use lexicographic monomial order.
The definition of the simplicial generators gives
\begin{equation}\label{eq:old-3-5}
 h_F=-x_F-\sum_{F<G\leq E}x_G.
\end{equation}

\begin{proposition}[Gr\"obner basis {\cite[Section 3]{FY}}]
\label{prop:simplicial-grobner}
For the order above, the following polynomials form a Gr\"obner basis
of the defining ideal in \(\R[x_F:\varnothing<F\leq E]\):
\[
\begin{array}{ll}
\displaystyle
 x_Fx_G,
 &F,G\text{ incomparable nonempty flats},\\[8pt]
\displaystyle
 x_Fh_G^{\rk(G)-\rk(F)},
 &\varnothing<F<G\leq E,\\[8pt]
 h_F^{\rk(F)},&\varnothing<F\leq E.
\end{array}
\]
\end{proposition}

The leading monomials are, respectively,
\(x_Fx_G\), \(x_Fx_G^{\rk(G)-\rk(F)}\), and \(x_F^{\rk(F)}\).
The standard monomials are the FY monomials
\(\prod_i x_{F_i}^{b_i}\), with the same admissible chains and exponent bounds
in the nested monomial basis; see Proposition~\ref{thm:nested-basis}.

\begin{proposition}[Mixed monomial bases]\label{lem:mixed-basis}
For each FY basis monomial
\(m=\prod_{i=1}^{p}x_{F_i}^{b_i}\), with the admissible chains and exponent bounds
in \eqref{eq:old-3-4}, choose integers \(0\leq c_i\leq b_i\) and set
\[
 \widetilde m=\prod_{i=1}^{p}x_{F_i}^{c_i}h_{F_i}^{b_i-c_i}.
\]
The choices may be made independently for each monomial \(m\).
The resulting elements \(\widetilde m\) form
a homogeneous basis of \(A(M)\).
The leading term of \(\widetilde m\) in the FY \(x\)-basis is
\((-1)^{\sum_i(b_i-c_i)}m\).
\end{proposition}

The following proof naturally extends the argument from \cite[proof of Proposition~3.3.2 and Corollary~3.3.3]{BES}.
\begin{proof}
By \eqref{eq:old-3-5}, expansion in the boundary
variables gives
\[
 \widetilde m=(-1)^{\sum_i(b_i-c_i)}m
       +\text{a linear combination of monomials smaller than }m.
\]
Reduction by the Gr\"obner basis only decreases monomials.
Since \(m\) is standard, its coefficient remains
\((-1)^{\sum_i(b_i-c_i)}\) after reduction to the FY basis.
In each degree the change-of-basis matrix is therefore triangular
with diagonal entries \(\pm1\), hence invertible.
\end{proof}

The mixed-basis proposition includes the following three cases:

\begin{enumerate}[label=\textup{(\roman*)}]
\item Taking \(c_i=b_i\) for every \(i\) gives the standard monomial basis
\(\prod_i x_{F_i}^{b_i}\) of \cite[Corollary 1]{FY}.
\item Taking \(c_i=0\) for every \(i\) gives the nested monomial
basis of \cite[Corollary 3.3.3]{BES}; see Proposition~\ref{thm:nested-basis}.
\item Taking \(c_i=1\) when \(F_i<E\), and \(c_i=0\) when
\(F_i=E\), gives the \(\alpha\)-chain basis from \Cref{prop:chain-basis}.
\end{enumerate}

\begin{definition}\label{def:alpha-subspaces}
For a loopless matroid \(M\), set
\begin{equation}\label{eq:old-3-1}
 H_\alpha(M)=\Span\{\alpha_M^j:0\leq j\leq\rk(M)-1\},\qquad
 J_\alpha(M)=\Span\{\alpha_M^j:0\leq j\leq\rk(M)-2\}.
\end{equation}
Set \(J_\alpha(M)=0\) in rank one. For a proper flat of rank at least
two, set
\begin{equation}\label{eq:old-3-2}
 D_F(M)=\psi_F\bigl(J_\alpha(M|F)\otimes A(M/F)\bigr).
\end{equation}
\end{definition}

\begin{proposition}[The \(\alpha\)-decomposition {\cite[Theorem 1.8]{BHMPW}}]\label{prop:D3}
There is a direct sum
\begin{equation}\label{eq:old-3-3}
 A(M)=H_\alpha(M)\oplus
       \bigoplus_{\substack{F<E\\\rk(F)\geq2}}D_F(M).
\end{equation}
Distinct displayed summands are orthogonal under the Poincar\'e
pairing in complementary degrees.
\end{proposition}

\begin{proof}
The monomials indexed by \((\varnothing,E)\) are \(\alpha_M^j\), for
\(0\leq j\leq\rk(M)-1\), since \(h_E=\alpha_M\).
They span \(H_\alpha(M)\) by its definition and are independent
by Proposition~\ref{prop:chain-basis}.
For an admissible flag
\(\mathcal F=(\varnothing=F_0<F=F_1<F_2<\cdots<F_p=E)\),
with \(F<E\), let \(u\) be the \(\alpha\)-chain monomial in \(A(M/F)\) indexed by
\(\varnothing=F/F<F_2/F<\cdots<F_p/F=E/F\), with exponents
\(j_2,\ldots,j_p\). Let \(\widetilde u\) be the product obtained
by replacing each quotient-flat label \(F_i/F\) by \(F_i\).
The defining lifting rule for the Gysin map
in Definition~\ref{def:Gysin} gives
\[
 b_{\mathcal F}(\mathbf j)
 =x_Fh_F^{j_1}\widetilde u
 =\psi_F(\alpha_{M|F}^{j_1}\otimes u).
\]
As the chain and exponents vary with \(F_1=F\), the monomial
\(u\) ranges over the \(\alpha\)-chain basis of \(A(M/F)\), and
\(j_1\) ranges over \(0\leq j_1\leq\rk(F)-2\).
These images therefore span \(D_F(M)\). They are distinct
members of the \(\alpha\)-chain basis of \(A(M)\), so they are independent.
Partitioning the basis in this way proves the direct sum.
This decomposition groups \(\alpha\)-chain monomials by their smallest proper flat,
with the chain \((\varnothing,E)\) giving the remaining summand.

The following orthogonality argument is closely related to
\cite[Lemma~5.1]{BHMPW}, with the calculation here expressed
in the \(\alpha\)-chain basis.  For orthogonality, bilinearity reduces the claim to
\(\deg_M(ab)=0\) for basis monomials \(a,b\) in distinct
summands from (\ref{eq:old-3-3}) with \(|a|+|b|=r-1\), where \(r=\rk(M)\).
At least one summand is \(D_F(M)\); take \(a\) in that summand
and write
\(a=\psi_F(\alpha_{M|F}^j\otimes u)\), with
\(0\leq j\leq f-2\) and \(f=\rk(F)\).
Without yet specifying which summand contains \(b\), suppose that \(\varphi_F(b)=1\otimes w\), with
\(w\in A^{|b|}(M/F)\). The projection formula
\eqref{eq:old-2-7} gives
\[
 ab=b\,\psi_F(\alpha_{M|F}^j\otimes u)
   =\psi_F\bigl(\varphi_F(b)(\alpha_{M|F}^j\otimes u)\bigr)
   =\psi_F(\alpha_{M|F}^j\otimes uw).
\]
Since \(|a|=1+|u|+j\),
\[
 |u|+|b|=r-2-j\geq r-f>\rk(M/F)-1.
\]
Thus \(uw=0\), since its degree exceeds the top degree of
\(A(M/F)\), and consequently \(ab=0\).
Now, for \(b=\alpha_M^q\in H_\alpha(M)\), the required pullback is
\(\varphi_F(b)=1\otimes\alpha_{M/F}^q\) by \eqref{eq:old-2-4}, hence $ab=0$ by the previous calculation.
For an \(\alpha\)-chain basis monomial \(b\in D_G(M)\) with \(F<G\), its
smallest proper flat is \(G\). All its flat labels therefore strictly
contain \(F\), so \eqref{eq:old-2-10} and \eqref{eq:old-2-3} show that \(\varphi_F\)
sends every factor into \(1\otimes A(M/F)\); the same argument
gives \(ab=0\). If \(G<F\), interchange \(a,b\) and \(F,G\).
Finally, if \(F\) and \(G\) are incomparable, \(a\) has a factor
\(x_F\) and \(b\) has a factor \(x_G\), so \(ab=0\) by the
FY relation \(x_Fx_G=0\).
These cases prove the assertion.
\end{proof}

\section{The asymptotic Gram matrix}\label{sec:limits}

In this section, we establish the main results of the article, namely \Cref{thm:matrix-limit}, \Cref{thm:main}, and \Cref{cor:perm-HR}.

\subsection{The rescaled basis and the individual terms}
Recall the ample family
\[
 L(s)=\sum_{\varnothing<H\leq E}s^{\lambda_H}h_H.
\]
The exponents satisfy \(\lambda_E=0\) and
\(\lambda_H>\lambda_G\) for \(H\subsetneq G\).
Throughout, \(s>0\); the matroid and exponents
are fixed.

Write \(b=b_{\mathcal F}(\mathbf j)\) for a monomial of
Definition~\ref{def:chain}, with
\(\mathcal F=(\varnothing=F_0<F_1<\cdots<F_p=E)\).

\begin{definition}[The rescaled basis]\label{def:rescaled-basis}
For the chain \(\mathcal F\), set
\[
 \omega_{\mathcal F}=\sum_{i=1}^{p}\lambda_{F_i}d_i,
\]
with $d_i$ as in \eqref{eq:block-endpoint}.  For \(b=b_{\mathcal F}(\mathbf j)\) and a specified product
\(P=h_{H_1}\cdots h_{H_m}\), set
\begin{equation}\label{eq:top-down-weights}
\begin{aligned}
 \sigma_M(b)&=\sum_{i=1}^{p}\lambda_{F_i}
                    \left(j_i-\frac{d_i}{2}\right)
             =-\frac{\omega_{\mathcal F}}2+
                    \sum_{i=1}^{p}\lambda_{F_i}j_i,\\
 \lambda_M(P)&=\sum_{\ell=1}^m\lambda_{H_\ell}.
\end{aligned}
\end{equation}
The weight is attached to the specified list of factors of \(P\),
not to its class modulo the Chow relations. For \(s>0\), define
\begin{equation}\label{eq:old-4-3}
 \widetilde b(s)
 =s^{\sigma_M(b)}b
 =s^{-\omega_{\mathcal F}/2}
   \left(\prod_{i=1}^{p-1}x_{F_i}
       \bigl(s^{\lambda_{F_i}}h_{F_i}\bigr)^{j_i}\right)h_E^{j_p}.
\end{equation}
\end{definition}

\begin{definition}[The rescaled Gram matrix]\label{def:rescaled-gram}
For \(0\leq2k\leq d\), let \(G^k(s)\) be the Gram matrix of
\(Q_{L(s)}^k\) in the basis \(\{\widetilde b(s):|b|=k\}\).
For degree-\(k\) \(\alpha\)-chain monomials \(b,b'\), its entries are
\[
 G^k(s)_{b,b'}
 =(-1)^k\deg_M\bigl(\widetilde b(s)\widetilde b'(s)L(s)^{d-2k}\bigr)
=(-1)^k s^{\sigma_M(b)+\sigma_M(b')}\deg_M\bigl(bb'L(s)^{d-2k}\bigr).
\]
\end{definition}

Although individual monomials $ \widetilde b(s)$ will not have a limit as $s\to0^+$ if ${\sigma_M(b)}<0$, the following theorem says that the rescaled Gram matrices will still have a limit.

\begin{theorem}[Limit of the Gram entries]\label{thm:gram-entry-limit}
Let \(0\leq2k\leq d\) and set \(m=d-2k\). Let
\(b=b_{\mathcal F}(\mathbf j)\) and
\(b'=b_{\mathcal F'}(\mathbf j')\) be degree-\(k\) \(\alpha\)-chain monomials.

If \(\mathcal F=\mathcal F'=(\varnothing=F_0<F_1<\cdots<F_p=E)\)
and \(q_i=d_i-j_i-j_i'\geq0\) for every \(i\), then
\(m=\sum_{i=1}^{p}q_i\) and, writing \(\mathbf q=(q_i)_{i=1}^{p}\),
\[
 \lim_{s\to0^+}G^k(s)_{b,b'}
 =(-1)^{k+p-1}\binom{m}{\mathbf q}.
\]
Otherwise, the limit is zero.
\end{theorem}
Here \(\binom{m}{\mathbf q}=m!/\prod_{i=1}^{p}q_i!\)
is the standard multinomial coefficient.  We emphasize that the matrices \(G^k(s)\) are Gram matrices in the
\(s\)-dependent $\alpha$-chain basis, not in the fixed $\alpha$-chain basis. In the latter,
the Gram matrices instead tend to those of \(\alpha_M\), which can
be degenerate.

For proving this theorem, we will expand the power of the ample class $L(s)^m$ and examine each monomial individually. For any nonnegative integer \(m\), the multinomial theorem gives
\begin{equation}\label{eq:monomial-expansion}
 L(s)^m
 =\sum_{\substack{(m_H)\geq0\\\sum_Hm_H=m}}
 \frac{m!}{\prod_Hm_H!}
 s^{\mathop{\scalebox{0.7}{\(\sum\)}}\nolimits_H m_H\lambda_H}\prod_Hh_H^{m_H},
\end{equation}
where \(H\) ranges over the nonempty flats of $M$.

\phantomsection\label{not:monomial-contributions}
We use the following notation throughout the remainder of this section.
Fix \(0\leq2k\leq d\), let
\[
 b=b_{\mathcal F}(\mathbf j),\qquad
 b'=b_{\mathcal F'}(\mathbf j')
\]
be degree-\(k\) \(\alpha\)-chain monomials, and set \(m=d-2k\).
Write \(p,p'\) for the numbers of nonempty flats in
\(\mathcal F,\mathcal F'\), respectively.
For a specified product \(P=h_{H_1}\cdots h_{H_m}\), where each
\(H_\ell\) is a nonempty flat, put
\[
 D=\deg_M(bb'P),\qquad
 \delta=\delta(b,b',P)
 =\lambda_M(P)+\sigma_M(b)+\sigma_M(b').
\]

When \(\mathcal F=\mathcal F'=(\varnothing=F_0<F_1<\cdots<F_p=E)\), set
\begin{equation}\label{eq:required-multiplicities}
 q_i=d_i-j_i-j_i'\qquad(1\leq i\leq p).
\end{equation}
If every \(q_i\geq0\), define the distinguished monomial
\begin{equation}\label{eq:surviving-monomial}
 P_0(b,b')=\prod_{i=1}^{p}h_{F_i}^{q_i}.
\end{equation}
We abbreviate this to \(P_0\) when \(b,b'\) are fixed.
The equality \(P=P_0\) means that each simplicial generator occurs
with the same multiplicity in the two products, not merely that
they represent the same Chow class.

For a multiplicity tuple \((m_H)\) defining \(P=\prod_Hh_H^{m_H}\),
\eqref{eq:monomial-expansion} and \eqref{eq:old-4-3} give the contribution
\[
 \frac{m!}{\prod_Hm_H!}
 s^{\,\lambda_M(P)+\sigma_M(b)+\sigma_M(b')}\deg_M(bb'P)
\]
to \(\deg_M(\widetilde b(s)\widetilde b'(s)L(s)^m)\).
 \Cref{thm:gram-entry-limit} will follow directly from the next result.

\begin{proposition}[Individual monomial contributions]\label{thm:monomial-estimate}
With the notation above,
\begin{enumerate}[label=(\roman*),leftmargin=*,itemsep=4pt]
\item If \(P_0\) is defined and \(P=P_0\), then
\begin{equation}\label{eq:surviving-sign}
 \delta=0,\qquad D=(-1)^{p-1}.
\end{equation}
\item If \(\delta\leq0\) and \(D\neq0\), then \(P=P_0\).
\end{enumerate}
\end{proposition}

\begin{proof}[Proof of Theorem~\ref{thm:gram-entry-limit}]
In the multinomial expansion, the contribution of
\(P=\prod_Hh_H^{m_H}\) to \(G^k(s)_{b,b'}\) is
\[
 (-1)^k\frac{m!}{\prod_Hm_H!}\,s^\delta D.
\]
If \(P_0\) is defined, then
\[
 \sum_iq_i=d-2(p-1)-2(k-p+1)=m.
\]
Thus \(P_0\) occurs in the expansion, and
Proposition~\ref{thm:monomial-estimate}\textup{(i)} gives its contribution as
\[
 (-1)^{k+p-1}\binom{m}{\mathbf q}.
\]
For every other monomial, Proposition~\ref{thm:monomial-estimate}\textup{(ii)}
implies that either \(D=0\) or \(\delta>0\), so its contribution tends to zero.
If \(P_0\) is undefined, this applies to every monomial.
Since the sum is finite, the theorem follows.
\end{proof}

\subsection{Intersection numbers and scaling exponents}
We proceed with proving \Cref{thm:monomial-estimate}.

\begin{lemma}\label{lem:scaling-cancellation}
If \(\mathcal F=\mathcal F'\) and every \(q_i\geq0\), so that
\(P_0\) is defined, then \(\delta(b,b',P_0)=0\).
\end{lemma}
\begin{proof}
Since \(P_0=\prod_{i=1}^{p}h_{F_i}^{q_i}\), its weight is
\[
 \lambda_M(P_0)=\sum_{i=1}^{p}\lambda_{F_i}q_i.
\]
The monomials \(b,b'\) have the same indexing chain, so the
definition of \(\sigma_M\) gives
\[
 \sigma_M(b)+\sigma_M(b')
 =\sum_{i=1}^{p}\lambda_{F_i}(j_i+j_i'-d_i)
 =-\sum_{i=1}^{p}\lambda_{F_i}q_i,
\]
where the last equality uses \(q_i=d_i-j_i-j_i'\). Therefore
\[
 \delta(b,b',P_0)
 =\lambda_M(P_0)+\sigma_M(b)+\sigma_M(b')
 =0.
\]
\end{proof}

After the basis rescaling, the contribution of \(P_0\) from
\eqref{eq:monomial-expansion} to
\(\deg_M(\widetilde b(s)\widetilde b'(s)L(s)^m)\)
is therefore independent of \(s\).

We first calculate \(D\) for the special case of $(i)$ in \Cref{thm:monomial-estimate}.

\begin{lemma}[The intersection number for the common chain]
\label{lem:flag-intersection}
Let \(\mathcal F=(\varnothing=F_0<F_1<\cdots<F_p=E)\) be an admissible flag, with
\(d_i\) as in \eqref{eq:block-endpoint}. Assume \(\mathcal F=\mathcal F'\)
and every \(q_i\geq0\), so that \(P_0\) is defined. Then
\[
 \deg_M\left(
bb'P_0
 \right)=(-1)^{p-1}.
\]
\end{lemma}
\begin{proof}
If \(p=1\), then \(bb'P_0=h_E^d\), whose degree is \(1\).
Henceforth assume \(p\geq2\).
First observe that 
\[
bb'P_0 = \left(\prod_{i=1}^{p-1}x_{F_i}^2h_{F_i}^{d_i}\right)h_E^{d_p}.
\]
For \(1\leq i\leq p\), set
\[
 N_i=(M|F_i)/F_{i-1},\qquad
 \alpha_i=\alpha_{N_i},\quad \beta_i=\beta_{N_i}.
\]
We regard \(\alpha_i,\beta_i\) as classes in the \(i\)-th factor
of \(\bigotimes_{i=1}^p A(N_i)\).
The top degree of \(A(N_i)\) is \(d_i+1\) for \(i<p\),
and the top degree of \(A(N_p)\) is \(d_p\).

Compose the pullback maps first at \(F_{p-1}\) in \(M\), then at
\(F_{p-2}\) in the restriction factor \(A(M|F_{p-1})\), and so on.
At each step leave the other tensor factors unchanged.
The resulting factors are \(A(N_1),\ldots,A(N_p)\) in this order.
Denote the composite by
\[
 \varphi_{\mathcal F}:A(M)\longrightarrow
                  \bigotimes_{i=1}^p A(N_i).
\]
Apply the Gysin map at \(F_1\) in \(M|F_2\), then at \(F_2\) in
\(M|F_3\), and continue up to \(F_{p-1}\) in \(M\). At each step,
apply the map to the first two tensor factors and leave
the other factors unchanged. Denote the composite by
\[
 \psi_{\mathcal F}:\bigotimes_{i=1}^p A(N_i)
                    \longrightarrow A^{\bullet+p-1}(M).
\]
For \(p=1\), both maps are the identity.
Set \(X=\prod_{i=1}^{p-1}x_{F_i}\).
By the definition of the Gysin map, each successive application
multiplies the product of previously introduced boundary generators
by \(x_{F_i}\). Thus
\(\psi_{\mathcal F}(1)=X\).
At each step, the projection formula in
Proposition~\ref{prop:local-maps} gives
\[
 \psi_{F_i}(\varphi_{F_i}(c))=x_{F_i}c
 \qquad\text{in }A(M|F_{i+1}).
\]
For \(j<i\), the identity
\(\varphi_{F_i}(x_{F_j})=x_{F_j}\otimes1\) allows the factors
introduced at earlier steps to be taken outside \(\psi_{F_i}\).
Applying these identities successively gives
\(\psi_{\mathcal F}(\varphi_{\mathcal F}(a))=Xa\).

Proposition~\ref{prop:pullback} gives
\begin{equation}\label{eq:flag-pullbacks}
 \varphi_{\mathcal F}(h_{F_i})=\alpha_i\quad(1\leq i\leq p),
 \qquad
 \varphi_{\mathcal F}(x_{F_i})=-\alpha_i-\beta_{i+1}
                       \quad(1\leq i<p).
\end{equation}
Thus, applying $\varphi_{F_i}$ to \(x_{F_i}\)  in \(M|F_{i+1}\)
gives
\[
 -\alpha_{M|F_i}\otimes1-1\otimes\beta_{N_{i+1}}
 \quad\text{in }A(M|F_i)\otimes A(N_{i+1}).
\]
If \(i\geq2\), the next pullback, at \(F_{i-1}\) in \(M|F_i\), gives
\[
 \varphi_{F_{i-1}}(\alpha_{M|F_i})
 =1\otimes\alpha_{(M|F_i)/F_{i-1}}
 =1\otimes\alpha_{N_i}.
\]
All subsequent pullbacks act on the restriction factor
\(A(M|F_{i-1})\), leaving \(\alpha_{N_i}\) and
\(\beta_{N_{i+1}}\) unchanged. If \(i=1\), there are no further
pullbacks and \(\alpha_{M|F_1}=\alpha_{N_1}\).
For \(i<p\), the pullback of \(h_{F_i}\) at \(F_i\) first gives
\(\alpha_{M|F_i}\otimes1\), and the remaining pullbacks give
\(\alpha_i\). For \(i=p\) and \(p\geq2\), the identity
\(\varphi_{F_{p-1}}(h_E)=1\otimes\alpha_{N_p}\) gives the same conclusion.

Set \(a=X\prod_{i=1}^p h_{F_i}^{d_i}\), so that \(Xa=bb'P_0\).
Since \(\varphi_{\mathcal F}\) is an algebra homomorphism, the
pullback formulas give
\[
 \varphi_{\mathcal F}(a)
 =\left(\prod_{i=1}^{p-1}(-\alpha_i-\beta_{i+1})\right)
   \prod_{i=1}^{p}\alpha_i^{d_i}.
\]

For a pure tensor \(z=z_1\otimes\cdots\otimes z_p\), with each
\(z_i\) in top degree, the degree formula at \(F_{p-1}\) writes
\(\deg_M\psi_{\mathcal F}(z)\) as \(\deg_{N_p}(z_p)\) times the
degree of the remaining class in \(A(M|F_{p-1})\). Repeating at
\(F_{p-2},\ldots,F_1\) gives \(\prod_i\deg_{N_i}(z_i)\).
Linearity then gives the degree identity for every top-degree \(z\).
Thus
\begin{equation}\label{eq:flag-projection}
 \deg_M\psi_{\mathcal F}(z)
       =\left(\bigotimes_{i=1}^p\deg_{N_i}\right)(z)
\end{equation}
for \(z\) of degree \(r-p\).

Since \(|a|=(p-1)+\sum_i d_i=r-p\), we can apply this identity
to \(z=\varphi_{\mathcal F}(a)\). Together with
\(\psi_{\mathcal F}(\varphi_{\mathcal F}(a))=Xa=bb'P_0\), this gives
\[
 \deg_M(bb'P_0)
 =\deg_M\psi_{\mathcal F}(\varphi_{\mathcal F}(a))
 =\left(\bigotimes_{i=1}^{p}\deg_{N_i}\right)
   \bigl(\varphi_{\mathcal F}(a)\bigr).
\]
Taking out the \(p-1\) minus signs gives
\begin{equation}\label{eq:flag-degree-product}
 (-1)^{p-1}
 \left(\bigotimes_{i=1}^p\deg_{N_i}\right)
 \left(\prod_{i=1}^p\alpha_i^{d_i}
       \prod_{i=1}^{p-1}(\alpha_i+\beta_{i+1})\right).
\end{equation}
Expand the last product. Suppose a term chooses at least one
\(\beta_{i+1}\), and take the largest such \(i\).
If \(i<p-1\), maximality of \(i\) means that the factor
\(\alpha_{i+1}+\beta_{i+2}\) contributes \(\alpha_{i+1}\).
Thus this term contains
\(\alpha_{i+1}^{d_{i+1}+1}\beta_{i+1}=0\):
this factor has degree \(d_{i+1}+2\), above the top degree
\(d_{i+1}+1\) of \(A(N_{i+1})\).
If \(i=p-1\), the term instead contains
\(\alpha_p^{d_p}\beta_p=0\), above the top degree \(d_p\).
Thus the only remaining term chooses every \(\alpha_i\).
Its degree is
\[
 \prod_{i=1}^{p-1}\deg_{N_i}(\alpha_i^{d_i+1})\,
 \deg_{N_p}(\alpha_p^{d_p})=1
\]
by Definition~\ref{def:degree-map}. Substitution in
\eqref{eq:flag-degree-product} gives \((-1)^{p-1}\).
\end{proof}

\begin{remark}
Dastidar--Ross calculate powers of boundary classes and degrees
along a flag in \cite[Corollary 3.5 and Proposition 3.6]{DR}.
In the notation of the preceding proof,
their classes \(\psi_{F_i}^-\) and \(\psi_{F_i}^+\) map under
\(\varphi_{\mathcal F}\) to \(\alpha_i\) and \(\beta_{i+1}\),
respectively. Their degree formula therefore gives
\eqref{eq:flag-degree-product}. Every term containing a beta class
vanishes as in the preceding proof.

Alternatively, set \(Q=\prod_{i=1}^p h_{F_i}^{d_i}\).
Starting with \(M\), perform \(d_p\) principal truncations at \(E\), then
\(d_{p-1}\) at \(F_{p-1}\), and so on.
Write \(N\) for the resulting matroid on \(E\).
Since \(d_i<\rk_M(F_i)-\rk_M(F_{i-1})\) for every \(i\),
the chain flats remain flats after these truncations
\cite[Lemma 3.3.9(1)]{BES}. Among these operations, only
truncations at \(F_1,\ldots,F_i\) decrease the rank of \(F_i\).
Consequently,
\[
 \rk(N)=r-\sum_{j=1}^p d_j=2p-1,\qquad
 \rk_N(F_i)=\rk_M(F_i)-\sum_{j=1}^i d_j=2i\quad(i<p).
\]
Proposition~\ref{prop:principal-truncation} gives
\[
 \deg_M\left(Q\prod_{i=1}^{p-1}x_{F_i}^2\right)
       =\deg_N\left(\prod_{i=1}^{p-1}x_{F_i}^2\right).
\]
The sum of the exponents of \(x_{F_1},\ldots,x_{F_i}\) is
\(2i=\rk_N(F_i)\). Thus the coefficient index
\(2i-\rk_N(F_i)\) in Eur's volume formula
\cite[Theorem 3.2]{Eur} is zero.
Every binomial factor is consequently \(\binom{1}{0}=1\), and
every reduced-characteristic-polynomial coefficient is the leading
coefficient \(1\). The sign is
\((-1)^{(2p-2)-(p-1)}=(-1)^{p-1}\).
\end{remark}

\phantomsection\label{not:weighted-counts}
Assume the union of \(\mathcal F\) and \(\mathcal F'\) is a chain,
and write it as \(\varnothing=G_0<G_1<\cdots<G_l<G_{l+1}=E\).
We use the following notation:
\begin{itemize}[leftmargin=*,itemsep=3pt]
\item For a specified product \(Z\) of $x$ and $h$ generators, let \(\nu_Z(G)\)
count its factors \(x_H\) and \(h_H\) with \(H\leq G\), with multiplicity.

\item Let \(\rho_i\) be the rank of the largest flat of \(\mathcal F\)
contained in \(G_i\); this flat can be \(F_0=\varnothing\).
Define \(\rho_i'\) in the same way for \(\mathcal F'\).
\item For each nonempty flat \(H\), let \(\widehat H\) be the
smallest member of the fixed chain \(G_1,\ldots,G_{l+1}\) containing \(H\).
\end{itemize}

Recall that \(P=h_{H_1}\cdots h_{H_m}\), where \(m=d-2k\).
For the next two lemmas, write \(\nu(G)=\nu_{bb'P}(G)\).

\begin{samepage}
\begin{lemma}
\label{lem:weighted-counts}
With this notation, one has
\begin{equation}\label{eq:weighted-counts}
 \delta(b,b',P)=
 \sum_{u=1}^m\bigl(\lambda_{H_u}-\lambda_{\widehat H_u}\bigr)
 +\sum_{v=1}^l(\lambda_{G_v}-\lambda_{G_{v+1}})
       \left(\nu(G_v)-\frac{\rho_v+\rho_v'}2\right).
\end{equation}
\end{lemma}
\end{samepage}
\begin{proof}
Write \(d_u'\) for the bounds associated to the chain \(\mathcal F'\).
If \(K=G_u\), with \(1\leq u\leq l+1\), then
\begin{equation}\label{eq:chain-weight-sum}
 \lambda_K=\sum_{v=u}^{l}
                         (\lambda_{G_v}-\lambda_{G_{v+1}}),
\end{equation}
since \(\lambda_{G_{l+1}}=\lambda_E=0\).
For \(K=E\), the sum is empty.

By definition,
\[
\begin{aligned}
 \delta(b,b',P)
 &=\lambda_M(P)+\sigma_M(b)+\sigma_M(b')\\
 &=\sum_{u=1}^{m}\lambda_{H_u}
   +\sum_{u=1}^{p-1}\lambda_{F_u}
       \left(j_u-\frac{d_u}{2}\right)
   +\sum_{u=1}^{p'-1}\lambda_{F_u'}
       \left(j_u'-\frac{d_u'}{2}\right),
\end{aligned}
\]
where the terms indexed by \(E\) vanish because \(\lambda_E=0\).
Separate the first sum as
\[
 \sum_{u=1}^{m}\lambda_{H_u}
 =\sum_{u=1}^{m}
    \bigl(\lambda_{H_u}-\lambda_{\widehat H_u}\bigr)
  +\sum_{u=1}^{m}\lambda_{\widehat H_u}.
\]
Applying \eqref{eq:chain-weight-sum} and interchanging the finite sums gives
\[
 \sum_{u=1}^{m}\lambda_{\widehat H_u}
 =\sum_{v=1}^{l}
   (\lambda_{G_v}-\lambda_{G_{v+1}})
   \#\{u:H_u\leq G_v\},
\]
since \(\widehat H_u\leq G_v\) if and only if \(H_u\leq G_v\).
Applying \eqref{eq:chain-weight-sum} to the weights \(\lambda_{F_u}\) and
\(\lambda_{F_u'}\), and collecting the three sums, gives
\[
\begin{aligned}
 \delta(b,b',P)={}&\sum_{u=1}^m(\lambda_{H_u}-\lambda_{\widehat H_u})\\
 &+\sum_{v=1}^l(\lambda_{G_v}-\lambda_{G_{v+1}})
 \left(
 \#\{u:H_u\leq G_v\}
 +\sum_{\substack{1\leq u<p\\F_u\leq G_v}}\left(j_u-\frac{d_u}{2}\right)
 +\sum_{\substack{1\leq u<p'\\F_u'\leq G_v}}\left(j_u'-\frac{d_u'}{2}\right)
 \right).
\end{aligned}
\]
If the nonempty flats of \(\mathcal F\) contained in \(G_v\) are
\(F_1,\ldots,F_t\), their bounds satisfy
\[
 \sum_{u=1}^t d_u
 =\sum_{u=1}^t\bigl(\rk(F_u)-\rk(F_{u-1})-2\bigr)
 =\rho_v-2t.
\]
This also holds for \(t=0\), with both sums empty.
Consequently,
\[
 \sum_{\substack{1\leq u<p\\F_u\leq G_v}}\left(j_u-\frac{d_u}{2}\right)
 =\sum_{\substack{1\leq u<p\\F_u\leq G_v}}(j_u+1)-\frac{\rho_v}{2}.
\]
The corresponding identity for \(\mathcal F'\) proves
\eqref{eq:weighted-counts}: since each \(j_u+1\) counts
one boundary factor and \(j_u\) simplicial factors, we have
\[
 \nu(G_v)=\#\{u:H_u\leq G_v\}
 +\sum_{\substack{1\leq u<p\\F_u\leq G_v}}(j_u+1)
 +\sum_{\substack{1\leq u<p'\\F_u'\leq G_v}}(j_u'+1).
\]
\end{proof}

\begin{lemma}\label{lem:weighted-nonnegativity}
With the preceding notation, suppose \(\nu(G_i)\geq\rk(G_i)\)
for \(1\leq i\leq l\). Then \(\delta\geq0\), with equality if and only if
\(P=P_0\).
\end{lemma}
\begin{proof}
\emph{Nonnegativity.}
Every term \(\lambda_{H_a}-\lambda_{\widehat H_a}\) is nonnegative,
with equality exactly when \(H_a=\widehat H_a\).
Also \(\lambda_{G_i}-\lambda_{G_{i+1}}>0\) for \(1\leq i\leq l\). We write
\[
 \nu(G_i)-\frac{\rho_i+\rho_i'}2
 =\nu(G_i)-\rk(G_i)
   +\frac{\rk(G_i)-\rho_i}{2}
   +\frac{\rk(G_i)-\rho_i'}{2}.
\]
The first term on the right is nonnegative by hypothesis. The other two
are nonnegative because \(\rho_i,\rho_i'\leq\rk(G_i)\): both are ranks
of flats contained in \(G_i\). Equation~\eqref{eq:weighted-counts} therefore gives
\(\delta\geq0\).

\emph{The equality case.}
If \(\delta=0\), every nonnegative summand in
\eqref{eq:weighted-counts} is zero. It follows that
\[
 H_a=\widehat H_a\quad\text{for every }a,\qquad
 \nu(G_i)=\rho_i=\rho_i'=\rk(G_i)\quad(1\leq i\leq l).
\]
A proper subflat has strictly smaller rank, so \(G_i\) belongs
to both chains. Hence \(\mathcal F=\mathcal F'\), and
\(H_a=\widehat H_a\) says that every factor of \(P\) is indexed by
a member of this common chain, possibly \(E\).
Since every generator appearing in the specified monomial expressions for
\(b,b'\), and \(P\) is indexed by a member of the common chain,
\(\nu(F_i)-\nu(F_{i-1})\) counts exactly the copies of \(x_{F_i}\) and
\(h_{F_i}\) in \(bb'P\).
For \(i<p\), these are two copies of \(x_{F_i}\), the \(j_i+j_i'\)
copies of \(h_{F_i}\) from \(bb'\), and the copies contributed by \(P\).
Thus
\[
\begin{aligned}
 2+j_i+j_i'+\#\{a:H_a=F_i\}
 &=\nu(F_i)-\nu(F_{i-1})\\
 &=\rk(F_i)-\rk(F_{i-1}),
\end{aligned}
\]
where for \(i=1\) we use \(\nu(F_0)=\rk(F_0)=0\).
Therefore the multiplicity of \(h_{F_i}\) in \(P\) is
\(d_i-j_i-j_i'\). At \(E\), the total degree gives
\[
 j_p+j_p'+\#\{a:H_a=E\}
 =(r-1)-\nu(F_{p-1})
 =r-1-\rk(F_{p-1})=d_p.
\]
Thus the multiplicity at \(E\) is \(d_p-j_p-j_p'\) as well.
If \(l=0\), the identity is simply
\(\delta=\sum_a\lambda_{H_a}\); equality forces every
\(H_a=E\), and the total degree again gives the stated multiplicity.
Thus \(P=P_0\).

Conversely, if \(P=P_0\), then \(\delta=0\) by
Lemma~\ref{lem:scaling-cancellation}.
\end{proof}

We next show that \(bb'P=0\) if \(\nu(G_i)<\rk(G_i)\) for some
proper flat \(G_i\) in the common refinement of the two chains.
We prove this using the following more general statement for an arbitrary
specified product \(Z\) of \(r-1\) generators.

\begin{lemma}[Vanishing from the top degree of a contraction]
\label{lem:deficient-count}
Let \(Z\) be a specified product of \(r-1\) generators \(x_H,h_H\)
in \(A(M)\), and suppose \(x_G\) occurs, where
\(\varnothing<G<E\).
If \(\nu_Z(G)<\rk(G)\), then \(Z=0\).
\end{lemma}
\begin{proof}
If a boundary factor \(x_H\) has \(H\) incomparable with \(G\),
then \(x_Gx_H=0\), so \(Z=0\).
Otherwise write \(Z=x_GUV\), where \(V\) is the product of all
factors whose indexing flats are not contained in \(G\).
The product \(U\) consists of the remaining \(\nu_Z(G)-1\) factors,
after removing one copy of \(x_G\).
By Proposition~\ref{prop:pullback},
\[
 \varphi_G(x_H)=1\otimes x_{H/G}\quad(H>G),\qquad
 \varphi_G(h_H)=1\otimes h_{(G\vee H)/G}\quad(H\nleq G).
\]
All \(r-1-\nu_Z(G)\) factors of \(V\) therefore map into
\(1\otimes A^1(M/G)\). Since
\[
 r-1-\nu_Z(G)>r-\rk(G)-1,
\]
the graded piece \(A^{r-1-\nu_Z(G)}(M/G)\) is zero.
Hence \(\varphi_G(V)=0\).
The projection formula and \(\psi_G(1\otimes1)=x_G\) now give
\[
 Z=x_GUV=\psi_G(\varphi_G(UV))=0.
\]
\end{proof}

\begin{proof}[Proof of Proposition~\ref{thm:monomial-estimate}]
\emph{(i).}
Lemmas~\ref{lem:scaling-cancellation} and~\ref{lem:flag-intersection}
give \(\delta=0\) and \(D=(-1)^{p-1}\), respectively.

\emph{(ii).}
Since \(D\neq0\), the two chains cannot contain incomparable flats.
Write the union of their nonempty proper flats as
\(G_1<\cdots<G_l\), possibly empty. For each \(i\), the generator
\(x_{G_i}\) occurs in \(bb'\), so Lemma~\ref{lem:deficient-count} forces
\[
 \nu(G_i)\geq\rk(G_i);
\]
otherwise \(bb'P=0\), contradicting \(D\neq0\).
Lemma~\ref{lem:weighted-nonnegativity} now gives \(\delta\geq0\).
Since \(\delta\leq0\), we have \(\delta=0\), and its equality statement
gives \(P=P_0\).
\end{proof}

We conclude this section by discussing the permutahedral specialization.  With \(\lambda_F=n-|F|\), we prove that replacing \(L(s)\) by \(L^\Pi(s)\), while keeping the same rescaled basis, leaves the entrywise limit in \Cref{thm:gram-entry-limit} unchanged.

\begin{lemma}\label{lem:subset-contributions}
Use the cardinality exponents \(\lambda_F=n-|F|\), where \(n=|E|\),
and put \(L(s)=\sum_{\varnothing<F\leq E}s^{n-|F|}h_F\).
Let \(0\leq2k\leq d\), let \(b,b'\) be degree-\(k\) \(\alpha\)-chain monomials,
and set \(m=d-2k\). Then
\[
 \deg_M\!\left(\widetilde b(s)\widetilde b'(s)
       \bigl(L^{\Pi}(s)^m-L(s)^m\bigr)\right)
 \longrightarrow0.
\]
More precisely, each individual summand in the subset expansion of
\(L^{\Pi}(s)^m\) that is indexed by at least one non-flat
subset has zero limit in this pairing.
\end{lemma}
\begin{proof}
Grouping the subsets in \eqref{eq:perm-class} according to their
closures gives
\[
 L^{\Pi}(s)=\sum_{\varnothing<F\leq E}s^{n-|F|}
 \left(1+\sum_{\substack{S\subsetneq F\\\cl_M(S)=F}}
                 s^{|F|-|S|}\right)h_F.
\]
The term \(1\) comes from \(S=F\); every other term in parentheses
has a strictly positive exponent. This does not by itself justify
the matrix limit, because the basis also depends on \(s\).
We check the contribution of each monomial in that basis.

Expand \eqref{eq:perm-class} over ordered lists \(S_1,\ldots,S_m\),
with every \(S_i\ne\varnothing\), and write \(H_i=\cl_M(S_i)\).
Put
\[
 D=\deg_M\!\left(bb'\prod_{i=1}^m h_{H_i}\right),\qquad
 \delta=\sigma_M(b)+\sigma_M(b')+\sum_{i=1}^m(n-|H_i|).
\]
Since
\[
 s^{\sum_{i=1}^m(n-|S_i|)}
 =s^{\sum_{i=1}^m(n-|H_i|)}
       s^{\sum_{i=1}^m(|H_i|-|S_i|)},
\]
the summand in the rescaled pairing is exactly
\[
 s^{\,\delta+\sum_{i=1}^m(|H_i|-|S_i|)}D.
\]
If \(D=0\), it is identically zero. If \(D\ne0\) and \(\delta\leq0\),
Proposition~\ref{thm:monomial-estimate}\textup{(ii)} gives
\(\prod_{i=1}^m h_{H_i}=P_0\), and part \textup{(i)} gives \(\delta=0\).
Thus \(D\ne0\) implies \(\delta\geq0\).
Each difference \(|H_i|-|S_i|\) is nonnegative and is positive
unless \(S_i=H_i\). Thus a non-flat subset forces a strictly
positive exponent. The remaining lists consist entirely of flats
and give exactly the expansion of \(L(s)^m\). There are finitely many lists,
which proves the limit. For \(m=0\), the difference is identically zero.
\end{proof}

\begin{remark}
The strict inequality used in this proof is
\(|S|<|\cl_M(S)|\) for a non-flat subset \(S\).
Exponents depending only on matroid rank would assign the same exponent
to \(S\) and \(\cl_M(S)\), since their ranks are equal.
\end{remark}

\begin{corollary}[The permutahedral matrix limit]\label{cor:perm-limit}
With \(\lambda_F=n-|F|\), the Gram matrix of
\(Q_{L^{\Pi}(s)}^k\) in the rescaled basis
\(\widetilde b(s)\) has, for \(0\leq2k\leq d\), the same entrywise
limit as \(G^k(s)\) in Theorem~\ref{thm:gram-entry-limit}.
\end{corollary}
\begin{proof}
Apply Lemma~\ref{lem:subset-contributions} to each pair of degree-\(k\)
basis monomials with \(m=d-2k\), and then apply
Theorem~\ref{thm:gram-entry-limit}.
\end{proof}

\subsection{The limiting blocks and their signatures}\label{subsec:product-forms}

Theorem~\ref{thm:gram-entry-limit} shows that the limit of \(G^k(s)\)
is block diagonal, with blocks indexed by admissible flags \(\mathcal F\).  We now show that these individual blocks are HR forms for products of projective spaces.

\begin{definition}
\label{def:chain-algebra}
Fix an admissible flag \(\mathcal F=(\varnothing=F_0<F_1<\cdots<F_p=E)\),
with \(d_i\) as in \eqref{eq:block-endpoint}.
Let \(V_{\mathcal F}\) be the span of the monomials
\(b_{\mathcal F}(\mathbf j)\), where \(0\leq j_i\leq d_i\).
Define
\begin{equation}\label{eq:old-3-12}
 B_{\mathcal F}=
 \bigotimes_{i=1}^{p}
 \frac{\R[\eta_i]}{(\eta_i^{d_i+1})}.
\end{equation}
This is the Chow ring of \(\prod_{i=1}^{p}\mathbb P^{d_i}\) with real coefficients,
with \(\eta_i\) the hyperplane class of the \(i\)-th factor.
All generators have degree one. For \(p=1\), the chain is \((\varnothing,E)\),
\(V_{(\varnothing,E)}=H_\alpha(M)\), and \(B_{(\varnothing,E)}=\R[\eta_1]/(\eta_1^r)\).
Normalize the degree map of \(B_{\mathcal F}\) and set
\begin{equation}\label{eq:old-4-4}
 \deg_{B_{\mathcal F}}\left(
 \prod_{i=1}^{p}\eta_i^{d_i}\right)=1,
 \qquad
 \Lambda_{\mathcal F}=\sum_{i=1}^{p}\eta_i.
\end{equation}
\end{definition}

\begin{proposition}\label{prop:chain-dimensions}
For \(b=b_{\mathcal F}(\mathbf j)\in V_{\mathcal F}\), put
\begin{equation}\label{eq:product-basis}
 \underline b=\prod_{i=1}^{p}\eta_i^{j_i}.
\end{equation}
The assignment \(T_{\mathcal F}(\underline b)=b\) extends to a
vector-space isomorphism
\(B_{\mathcal F}^q\cong V_{\mathcal F}\cap A^{q+p-1}(M)\).
Consequently,
\begin{equation}\label{eq:old-3-13}
 \dim A^k(M)=\sum_{\mathcal F}\dim B_{\mathcal F}^{k-p+1},
\end{equation}
with negative graded pieces zero. The sum is over admissible flags,
and \(p\) counts the nonempty flats of each flag.
\end{proposition}
\begin{proof}
By Proposition~\ref{prop:chain-basis}, the exponents range
independently over \(0\leq j_i\leq d_i\). These are exactly the
monomial exponents in \(B_{\mathcal F}\), so the assignment is
bijective, including \(d_p=0\).
The degree formula gives
\[
 |b|=p-1+\sum_i j_i=|\underline b|+p-1.
\]
Every \(\alpha\)-chain monomial belongs to exactly one \(V_{\mathcal F}\),
so summing dimensions gives \eqref{eq:old-3-13}.
\end{proof}

The shift is the number \(p-1\) of nonempty proper flats.
The map \(T_{\mathcal F}\) is not asserted to preserve multiplication:
\(T_{\mathcal F}(1)=\prod_{i=1}^{p-1}x_{F_i}\).

\begin{proposition}[Identification of the limiting blocks]\label{prop:block-limit}
Let \(0\le2k\le d\). After ordering the rows and columns by the
subspaces \(V_{\mathcal F}\),
\begin{equation}\label{eq:old-4-6}
 G^k(0)
 =\bigoplus_{\mathcal F}
 \operatorname{Gram}\!\left(Q_{\Lambda_{\mathcal F}}^{k-p+1}\right).
\end{equation}
The sum is over admissible flags \(\mathcal F\),
with \(p-1\leq k\) nonempty proper flats.
For each such flag, the algebra \(B_{\mathcal F}\) has top degree
\begin{equation}\label{eq:old-3-14}
 \sum_{i=1}^{p}d_i=d-2(p-1).
\end{equation}
Each Gram matrix is taken in the monomial basis
of \(B_{\mathcal F}^{k-p+1}\) in \eqref{eq:product-basis}.
The form on \(B_{\mathcal F}^{k-p+1}\) is
\begin{equation}\label{eq:old-4-7}
 Q_{\Lambda_{\mathcal F}}^{k-p+1}(x,y)
 =(-1)^{k-p+1}\deg_{B_{\mathcal F}}
                  (xy\Lambda_{\mathcal F}^{d-2k}).
\end{equation}
\end{proposition}
\begin{proof}
The top degree of \(B_{\mathcal F}\) is the sum of the largest
allowed exponents. By \eqref{eq:block-endpoint},
\[
 \sum_{i=1}^{p}d_i=f_p-f_0-2(p-1)-1=d-2(p-1).
\]
Proposition~\ref{prop:chain-dimensions} identifies
\(V_{\mathcal F}\cap A^k(M)\) with \(B_{\mathcal F}^{k-p+1}\).
The exponent of \(\Lambda_{\mathcal F}\) in the Hodge--Riemann form
on \(B_{\mathcal F}^{k-p+1}\) is therefore
\[
 \bigl(d-2(p-1)\bigr)-2(k-p+1)=d-2k.
\]

For degree-\(k\) \(\alpha\)-chain monomials \(b,b'\) indexed by \(\mathcal F\), set
\(m=d-2k\), and let \(\underline b,\underline b'\) be the corresponding monomials
of \eqref{eq:product-basis}. Expanding
\(Q_{\Lambda_{\mathcal F}}^{k-p+1}(\underline b,\underline b')\) gives
\[
 \begin{cases}
 (-1)^{k-p+1}\dfrac{m!}{\prod_i q_i!},
 & q_i=d_i-j_i-j_i'\geq0\text{ for every }i,\\[4pt]
 0,&\text{otherwise}.
 \end{cases}
\]
Since \((-1)^{k-p+1}=(-1)^{k+p-1}\),
Theorem~\ref{thm:gram-entry-limit} identifies this value with
\(G^k(0)_{b,b'}\).
Entries of \(G^k(0)\) pairing monomials with different chains of proper
flats are zero by the same theorem.
This proves the displayed matrix identity.
\end{proof}

\begin{lemma}[Hodge--Riemann for products of projective spaces; cf. {\cite[Proposition 7.7]{AHK}} and
{\cite[Theorems 6.25 and 6.32]{Voisin}}]
\label{lem:product-HR}
Let \(p\geq1\), \(n_1,\ldots,n_p\geq0\), and
\[
 B=\R[\eta_1,\ldots,\eta_p]/
       (\eta_1^{n_1+1},\ldots,\eta_p^{n_p+1}),\qquad
 \deg_B(\eta_1^{n_1}\cdots\eta_p^{n_p})=1.
\]
For positive real \(c_i\), the class \(\sum_i c_i\eta_i\) satisfies
Hard Lefschetz and Hodge--Riemann in every degree.
\end{lemma}

For a finite-dimensional graded algebra \(B\), write
\begin{equation}\label{eq:old-5-1}
 \Delta_j(B)=\dim B^j-\dim B^{j-1},\qquad B^{-1}=0.
\end{equation}

\begin{proposition}[Signature of the direct sum]\label{prop:global-inertia}
For every \(0\leq 2k\leq d\), the matrix \(G^k(0)\) in
Proposition~\ref{prop:block-limit} is nondegenerate and has signature
\[
 \sum_{j=0}^k(-1)^{k-j}\Delta_j(M),
 \qquad
 \Delta_j(M)=\dim A^j(M)-\dim A^{j-1}(M).
\]

\end{proposition}
\begin{proof}
\emph{The signature of one block.}
Fix an admissible flag \(\mathcal F\) with \(p-1\leq k\) nonempty proper flats.
Its block is the form \(Q_{\Lambda_{\mathcal F}}^{k-p+1}\)
on \(B_{\mathcal F}^{k-p+1}\).
Lemma~\ref{lem:product-HR} gives Hard Lefschetz and Hodge--Riemann
for \(B_{\mathcal F}\) with the class \(\Lambda_{\mathcal F}\).
The signature formula from the Lefschetz decomposition
(Lemma~\ref{lem:full-form} below) therefore gives its signature:
\[
 \sum_{i=0}^{k-p+1}(-1)^{k-p+1-i}\Delta_i(B_{\mathcal F}).
\]
Chains with \(p-1>k\) contribute zero.

\emph{The sum of the signatures.}
The \(\alpha\)-chain basis dimension identity \eqref{eq:old-3-13}, and its
first difference, are
\[
 \dim A^j(M)=\sum_{\mathcal F}\dim B_{\mathcal F}^{j-p+1},\qquad
 \Delta_j(M)=\sum_{\mathcal F}\Delta_{j-p+1}(B_{\mathcal F}),
\]
where negative degrees and indices give zero. In each summand, \(p\)
counts the nonempty flats of its admissible flag \(\mathcal F\). Setting \(j=i+p-1\) in the
sum of the block signatures now gives
\begin{equation}\label{eq:signature-sum}
 \sum_{\mathcal F}\sum_{i=0}^{k-p+1}
       (-1)^{k-p+1-i}\Delta_i(B_{\mathcal F})
 =\sum_{j=0}^k(-1)^{k-j}\Delta_j(M).
\end{equation}
Finally, Lemma~\ref{lem:product-HR} makes every block nondegenerate,
so the whole matrix is nondegenerate.
\end{proof}

We now show that the inertias of the \(G^k(s)\) for $s$ sufficiently small are equal to the inertias of $G^k(0)$.

\begin{corollary}[Signature for small positive \(s\)]\label{cor:small-s-inertia}
For every \(0\leq2k\leq d\), the form \(Q_{L(s)}^k\) is nondegenerate
and has the same signature as \(G^k(0)\) for all sufficiently small
positive \(s\).
\end{corollary}
\begin{proof}
Proposition~\ref{prop:global-inertia} shows that \(G^k(0)\) is nonsingular.
The assertion for a zero-dimensional space is immediate.
Otherwise, the ordered eigenvalues of \(G^k(s)\) depend
continuously on its entries. Those of \(G^k(0)\) have a positive minimum
absolute value, so their signs persist for \(G^k(s)\) when \(s\) is
sufficiently small and positive.

The change from the fixed \(\alpha\)-chain basis to the rescaled basis is
given by the diagonal matrix
\[
 C(s)=\operatorname{diag}_{|b|=k}\bigl(s^{\sigma_M(b)}\bigr),
\]
which is invertible for every \(s>0\).
By Sylvester's law of inertia, \(Q_{L(s)}^k\) has the same inertia
as \(G^k(s)\), and hence as \(G^k(0)\) for all sufficiently small
positive \(s\).
\end{proof}

\begin{proof}[Proofs of Theorem~\ref{thm:matrix-limit},
Corollary~\ref{thm:main}, and Corollary~\ref{cor:perm-HR}]
\leavevmode\par
\noindent\emph{Theorem~\ref{thm:matrix-limit}:} Proposition~\ref{prop:chain-basis} gives the homogeneous basis of
\(\alpha\)-chain monomials. Rescale these monomials by
\eqref{eq:old-4-3}; their degree-\(k\) Gram matrix is \(G^k(s)\).
Theorem~\ref{thm:gram-entry-limit} gives its limit \(G^k(0)\),
and Proposition~\ref{prop:block-limit} identifies its blocks with the
stated Hodge--Riemann forms on products of projective spaces.

\noindent\emph{Corollary~\ref{thm:main}:} Proposition~\ref{prop:global-inertia} and Corollary~\ref{cor:small-s-inertia}
show that \(Q_{L(s)}^k\) is nondegenerate and has the signature in
\eqref{eq:old-5-2} for all sufficiently small positive \(s\).
There are finitely many degrees \(k\), so one threshold \(s_0>0\)
works for all of them. Poincar\'e duality and the signature criterion from the Lefschetz decomposition in
Lemma~\ref{lem:full-form} now imply Hard Lefschetz and
the Hodge--Riemann relations for \(L(s)\).

\noindent\emph{Corollary~\ref{cor:perm-HR}:} This follows from Corollary~\ref{cor:perm-limit} combined with the same arguments used for \Cref{thm:matrix-limit} and \Cref{thm:main}.
\end{proof}

\begin{remark}\label{rem:building-sets}
The limiting decomposition of the Hodge--Riemann forms appears
to extend to arbitrary building sets \(\mathcal G\) in the lattice
of flats of \(M\).
Define \(h_F=-\sum_{G\in\mathcal G,\;G\geq F}x_G\), and modify
the Feichtner--Yuzvinsky monomial basis by replacing each positive
power \(x_F^a\) with \(x_Fh_F^{a-1}\), using \(h_F^a\) instead
when \(F\) is maximal in \(\mathcal G\).
The ample family becomes
\(L_{\mathcal G}(s)=\sum_{F\in\mathcal G}s^{\lambda_F}h_F\),
with weights strictly decreasing along inclusions and zero
at maximal elements.
We expect the analogous diagonal rescaling to yield a direct sum
of Hodge--Riemann forms for products of projective spaces,
with blocks indexed by the distinct nested sets obtained by
adjoining all maximal elements of \(\mathcal G\) to the supports
of Feichtner--Yuzvinsky basis monomials.
Each flat \(F\) in the indexing nested set contributes one
projective-space factor, whose dimension is the upper bound on
the \(h_F\)-exponent in the modified basis for that nested set.
\end{remark}

\subsection{An example}\label{sec:worked-example}

Take \(M=U_{9,9}\) on \(E=\{1,\ldots,9\}\) and \(k=3\).
Thus \(d=8\) and \(d-2k=2\). Counting the flags and exponent choices
in Proposition~\ref{prop:chain-dimensions} gives
\(\dim A^3(M)=88{,}234\), so \(G^3(s)\) is an
\(88{,}234\times88{,}234\) matrix. Its limit has \(70{,}852\)
nonempty blocks, distributed as follows:
\[
 \begin{array}{c|rrr}
 \text{block size}&1&2&3\\ \hline
 \text{number of blocks}&58{,}006&8{,}310&4{,}536
 \end{array}
\]
For a fixed rank sequence \(f_1,\ldots,f_p=9\), there are
\(9!/\prod_{i=1}^p(f_i-f_{i-1})!\) flags. Each corresponding block
has size equal to the number of tuples \(0\leq j_i\leq d_i\) with
\(\sum_i j_i=4-p\).

Choose
\[
 \lambda_H=9-|H|,\qquad
 L(s)=\sum_{\varnothing\ne H\subseteq E}s^{9-|H|}h_H.
\]
Consider the admissible flag
\[
 \mathcal F=(\varnothing=F_0<F_1<F_2=E),\qquad
 F_1=F=\{1,\ldots,5\}.
\]
Its bounds are \(d_1=5-2=3\) and \(d_2=9-5-1=3\).
The three degree-three \(\alpha\)-chain monomials for this flag are
\[
 b_1=x_Fh_F^2,\qquad b_2=x_Fh_Fh_E,\qquad b_3=x_Fh_E^2.
\]
Since \(\lambda_F=4\) and \(\lambda_E=0\), their rescaling exponents
are \(\sigma_M(b_i)=2,-2,-6\), respectively. Write
\(G_{\mathcal F}^3(s)\) for the principal submatrix in the ordered basis
\[
 s^2b_1,\qquad s^{-2}b_2,\qquad s^{-6}b_3.
\]
Proposition~\ref{prop:block-limit} gives
\begin{equation}\label{eq:example-small-block}
 G_{\mathcal F}^3(0)=
 \begin{pmatrix}0&1&2\\1&2&1\\2&1&0\end{pmatrix}.
\end{equation}
This is the Gram matrix of the degree-two Hodge--Riemann form for
\(\mathbb P^3\times\mathbb P^3\).
Take \(B=\R[u,v]/(u^4,v^4)\), normalized by \(\deg_B(u^3v^3)=1\).
The entries are \(\deg_B(aa'(u+v)^2)\) for
\(a,a'\in\{u^2,uv,v^2\}\).

\emph{The central entry.}
Let \(g(s)=G_{\mathcal F}^3(s)_{2,2}\). Before evaluating any
intersection numbers, its full expansion is
\begin{equation}\label{eq:example-central-expansion}
 \begin{aligned}
 g(s)&=-s^{-4}\deg_M(x_F^2h_F^2h_E^2L(s)^2)\\
 &=-\sum_{\substack{H,K\subseteq E\\|H|,|K|\geq2}}
 s^{14-|H|-|K|}D_{H,K},\qquad
 D_{H,K}=\deg_M(x_F^2h_F^2h_E^2h_Hh_K).
 \end{aligned}
\end{equation}
We omit singletons because their simplicial generators are zero.
There are \(502\) remaining generators, hence \(502^2=252{,}004\)
ordered terms in this sum. Recall that the total exponent is
\[
 \delta(b_2,b_2,h_Hh_K)
 =2\sigma_M(b_2)+\lambda_H+\lambda_K
 =-4+(9-|H|)+(9-|K|)=14-|H|-|K|.
\]
It ranges from \(-4\) to \(10\). The minus sign in
\eqref{eq:example-central-expansion} is the sign \((-1)^3\) in the
Hodge--Riemann form.

\emph{The intersection numbers.}
We calculate \(D_{H,K}\) for every pair \(H,K\) in
\eqref{eq:example-central-expansion}. The Gysin degree formula of
Proposition~\ref{prop:local-maps} gives
\[
 D_{H,K}=(\deg_{M|F}\otimes\deg_{M/F})
 \bigl(\varphi_F(x_Fh_F^2h_E^2)
       \varphi_F(h_H)\varphi_F(h_K)\bigr).
\]
Here \(M|F=U_{5,5}\) and \(M/F=U_{4,4}\), so only the component
of degree four in the restriction factor and degree three in the
contraction factor contributes. The pullback formulas give
\[
 \varphi_F(x_Fh_F^2h_E^2)
 =-\alpha_{M|F}^3\otimes\alpha_{M/F}^2
  -\alpha_{M|F}^2\otimes\beta_{M/F}\alpha_{M/F}^2.
\]
These summands have respective degrees \((3,2)\) and \((2,3)\).
To determine which can contribute after multiplication, use
\[
 \varphi_F(h_H)=
 \begin{cases}
 h_H\otimes1,&H\subseteq F,\\
 1\otimes h_{H\setminus F},&H\nsubseteq F.
 \end{cases}
\]
The second expression is zero if \(|H\setminus F|=1\).
The same formulas apply to \(K\).

\emph{Both \(H,K\subseteq F\).}
Multiplication by \(h_Hh_K\otimes1\) gives degrees \((5,2)\)
and \((4,3)\). The first summand is therefore zero, and
\[
 D_{H,K}
 =-\deg_{M|F}(\alpha_{M|F}^2h_Hh_K)
    \deg_{M/F}(\beta_{M/F}\alpha_{M/F}^2).
\]
By Proposition~\ref{prop:principal-truncation}, multiplying by
\(\alpha^2\) before taking degree is equivalent to truncating twice
at the top flat. For the contraction factor, this gives
\[
 \deg_{U_{4,4}}(\beta\alpha^2)
 =\deg_{U_{2,4}}(\beta)=3,
\]
since \(\beta=3\alpha\) in \(A(U_{2,4})\).
For the restriction factor, the two truncations give \(U_{3,5}\).
The image of \(h_H\) in this ring is \(\alpha-x_H\) if
\(|H|=2\), and \(\alpha\) if \(|H|\geq3\).
For two-element flats, the FY relations give
\[
 \alpha x_H=0,\qquad h_H^2=0,\qquad
 x_Hx_K=0\quad(H\ne K).
\]
Thus the product of the images of \(h_H,h_K\) is zero if
\(H=K\) has size two, and equals \(\alpha^2\) otherwise.
Consequently,
\[
 \deg_{U_{5,5}}(\alpha^2h_Hh_K)
 =\begin{cases}0,&H=K,\ |H|=2,\\1,&\text{otherwise}.\end{cases}
\]
Since \(|H|,|K|\geq2\), this gives \(D_{H,K}=-3\) exactly
when \(|H\cup K|\geq3\), and zero otherwise.

\emph{Exactly one of \(H,K\) is contained in \(F\).}
Assume \(H\subseteq F\) and \(K\nsubseteq F\).
If \(|K\setminus F|=1\), the pullback of \(h_K\) is zero.
Otherwise, multiplication by \(h_H\otimes h_{K\setminus F}\)
gives degrees \((4,3)\) and \((3,4)\), so only the first summand
contributes:
\[
 D_{H,K}
 =-\deg_{U_{5,5}}(\alpha^3h_H)
    \deg_{U_{4,4}}(\alpha^2h_{K\setminus F})=-1.
\]
Indeed, three top-flat truncations in the first factor and two in
the second give \(U_{2,5}\) and \(U_{2,4}\), respectively.
Since \(|H|,|K\setminus F|\geq2\), both remaining simplicial
generators map to the alpha class, of degree one.
The case with \(H,K\) interchanged is identical.

\emph{Neither \(H\) nor \(K\) is contained in \(F\).}
Both pullbacks lie in the contraction factor. The two products
then have degrees \((3,4)\) and \((2,5)\), both exceeding its
top degree three. Hence \(D_{H,K}=0\).

Together, these calculations give
\begin{equation}\label{eq:example-central-degrees}
 D_{H,K}=
 \begin{cases}
 -3,&H,K\subseteq F,\quad |H\cup K|\geq3,\\
 -1,&H\subseteq F,\quad |K\setminus F|\geq2,
       \quad\text{or with \(H,K\) interchanged},\\
 0,&\text{otherwise}.
 \end{cases}
\end{equation}

\emph{Collecting the terms.}
Counting subsets gives
\[
 \begin{aligned}
 \sum_{\substack{H\subseteq F\\|H|\geq2}}s^{9-|H|}
 &=s^4(1+5s+10s^2+10s^3),\\
 \sum_{\substack{K\subseteq E\\|K\setminus F|\geq2}}s^{9-|K|}
 &=(1+s)^5(1+4s+6s^2).
 \end{aligned}
\]
The minus sign in \eqref{eq:example-central-expansion} cancels the
negative sign of each nonzero \(D_{H,K}\).
The \(-1\) case in \eqref{eq:example-central-degrees} contributes
twice the product of these sums, multiplied by \(s^{-4}\).
The \(-3\) case contributes three times the square of the first sum,
multiplied by \(s^{-4}\), except for the ten pairs \(H=K\) of size two.
Consequently the complete entry is
\begin{equation}\label{eq:example-central-polynomial}
 \begin{aligned}
 g(s)={}&2(1+s)^5(1+5s+10s^2+10s^3)(1+4s+6s^2)\\
 &+3s^4\bigl((1+5s+10s^2+10s^3)^2-10s^6\bigr)\\
 ={}&2+28s+182s^2+720s^3+1913s^4+3562s^5\\
 &+4713s^6+4432s^7+2960s^8+1400s^9+390s^{10}.
 \end{aligned}
\end{equation}

The constant term comes only from \((H,K)=(F,E)\) and \((E,F)\),
each with \(\delta=0\) and \(D_{H,K}=-1\). All negative-exponent
terms have zero intersection number: if \(D_{H,K}\ne0\),
\eqref{eq:example-central-degrees} gives \(|H|+|K|\leq14\).
For instance, \(H=K=E\) contributes
\[
 -s^{-4}\deg_M(x_F^2h_F^2h_E^4)=0,
\]
by the FY relation \(x_Fh_E^4=0\). In contrast,
\(H=\{1,2,3,4\}\), \(K=E\) has \(\delta=1\) and
\(D_{H,E}=-1\), so its signed contribution is \(+s\), which tends
to zero. Thus \(g(0)=2\), although the unevaluated sum contains
negative powers and the evaluated entry has nonzero higher-order terms.

\section{From the limiting matrix to Hodge--Riemann}\label{sec:signature}

This section recalls established arguments that, together with
Poincar\'e duality, derive the K\"ahler package for matroids from
the signature calculations in Section~\ref{sec:limits}.
We use the Lefschetz decomposition and McMullen's local
Hodge--Riemann and continuity arguments \cite{McMullen,FK},
in the formulation of \cite[Section 7]{AHK}.
We include the proofs for completeness.

In the first subsection, Poincar\'e duality identifies nondegeneracy
of the Hodge--Riemann forms with Hard Lefschetz. The Lefschetz
decomposition then gives a criterion for HR in terms of the signatures
of these forms on the full graded pieces, rather than their restrictions
to primitive classes. This is the criterion used in
Section~\ref{sec:limits} to deduce HL and HR for \(L(s)\).

The second subsection extends HR from one ample class for each matroid
to every class in \(K_M\). Induction on rank and preservation of the
K\"ahler package under tensor products \cite[Proposition 7.7]{AHK}
give HR on the stars of rays. A local calculation then proves HL for
every class in \(K_M\). Consequently, the Hodge--Riemann forms remain
nondegenerate along the segment joining \(L(s)\) to any other ample
class. Their signatures are constant along this segment, so the
criterion from the first subsection gives HR at the other endpoint.

\subsection{Lefschetz decomposition and signatures}

Let \(R=\bigoplus_{j=0}^D R^j\) be a finite-dimensional commutative
graded real algebra with \(R^0=\R\) and a degree map
\(\deg_R:R^D\to\R\) giving perfect pairings
\(R^j\times R^{D-j}\to\R\). Such an algebra is called a
\emph{Poincar\'e-duality algebra}. For \(L\in R^1\) and
\(0\leq2q\leq D\), recall the signed form and primitive subspace
\[
 \begin{aligned}
 Q_L^q(a,b)&=(-1)^q\deg_R(abL^{D-2q})\qquad(a,b\in R^q),\\
 P_L^q&=\ker\!\left(L^{D-2q+1}:R^q\longrightarrow R^{D-q+1}\right).
 \end{aligned}
\]
Also write \(\Delta_j(R)=\dim R^j-\dim R^{j-1}\), with \(R^{-1}=0\).

\begin{lemma}[Signature criterion from the Lefschetz decomposition
{\cite[Proposition 7.6]{AHK}}]\label{lem:full-form}
The class \(L\) satisfies Hard Lefschetz and Hodge--Riemann in all
degrees if and only if, for each \(0\leq q\leq D/2\), the form
\(Q_L^q\) on \(R^q\) is nondegenerate and
\begin{equation}\label{eq:old-5-2}
 \operatorname{sign}(Q_L^q)
 =\sum_{j=0}^q(-1)^{q-j}\Delta_j(R).
\end{equation}
\end{lemma}
\begin{proof}
Fix \(0\leq2q\leq D\). Poincar\'e duality says that the multiplication pairing
\[
 R^q\times R^{D-q}\longrightarrow\R,\qquad
 (b,u)\longmapsto\deg_R(bu)
\]
is nondegenerate. In particular, \(\dim R^q=\dim R^{D-q}\).

For \(a,b\in R^q\),
\[
 Q_L^q(a,b)=(-1)^q\deg_R\!\left(b\,L^{D-2q}a\right).
\]
By nondegeneracy of the multiplication pairing,
\[
 Q_L^q(a,b)=0\text{ for every }b\in R^q
 \quad\Longleftrightarrow\quad
 L^{D-2q}a=0.
\]
Thus \(Q_L^q\) is nondegenerate precisely when multiplication by
\(L^{D-2q}\) is injective. Since its source and target have the same
finite dimension, this is equivalent to the Hard Lefschetz isomorphism
\[
 L^{D-2q}:R^q\xrightarrow{\sim}R^{D-q}.
\]
It remains to prove, assuming Hard Lefschetz, that the Hodge--Riemann
relations are equivalent to the signature formula \eqref{eq:old-5-2}.

\emph{The Lefschetz decomposition.}
Since \(R^{D+1}=0\), we have \(P_L^0=R^0\).
For \(1\leq q\leq D/2\), multiplication by \(L\) is injective on \(R^{q-1}\).
Indeed, if \(a\in R^{q-1}\) and \(La=0\), then
\[
 L^{D-2q+2}a=L^{D-2q+1}(La)=0,
\]
and Hard Lefschetz in degree \(q-1\) gives \(a=0\). We claim
\begin{equation}\label{eq:old-5-6}
 Q_L^q(La,Lb)=-Q_L^{q-1}(a,b),\qquad
 (LR^{q-1})^{\perp_{Q_L^q}}=P_L^q.
\end{equation}
The first identity follows immediately from the definition of the signed forms.
For the second identity, orthogonality of \(v\in R^q\) to \(LR^{q-1}\) says
\(\deg_R(vaL^{D-2q+1})=0\) for all \(a\in R^{q-1}\).
The perfect pairing with \(R^{D-q+1}\) makes this equivalent to
\(vL^{D-2q+1}=0\), which is the condition \(v\in P_L^q\).

We have identified \(P_L^q\) as the orthogonal complement of \(LR^{q-1}\).
To obtain the direct-sum decomposition, we also check that the restriction
of \(Q_L^q\) to \(LR^{q-1}\) is nondegenerate.
By Poincar\'e duality and Hard Lefschetz, \(Q_L^{q-1}\) is nondegenerate.
The first identity in \eqref{eq:old-5-6} therefore shows that the restriction
of \(Q_L^q\) to \(LR^{q-1}\) is nondegenerate. In particular, if
\(La\in P_L^q\), then
\[
 0=Q_L^q(La,Lb)=-Q_L^{q-1}(a,b)
 \qquad\text{for every }b\in R^{q-1}.
\]
Thus \(a=0\), and \(LR^{q-1}\cap P_L^q=\{0\}\).
For every \(v\in R^q\), nondegeneracy of the restriction of \(Q_L^q\)
to \(LR^{q-1}\) gives a unique \(w\in LR^{q-1}\) satisfying
\[
 Q_L^q(w,u)=Q_L^q(v,u)\qquad\text{for every }u\in LR^{q-1}.
\]
Thus \(v-w\in P_L^q\). Together with the zero intersection, this proves
\[
 R^q=LR^{q-1}\oplus P_L^q.
\]
This direct sum is orthogonal for \(Q_L^q\). Taking dimensions gives
\[
 \dim P_L^q=\dim R^q-\dim LR^{q-1}
 =\dim R^q-\dim R^{q-1}=\Delta_q(R),
\]
where the second equality uses injectivity of multiplication by \(L\).
Iterating the decomposition gives
\[
 R^q=\bigoplus_{j=0}^q L^{q-j}P_L^j,
 \qquad
 Q_L^q(L^{q-j}a,L^{q-j}b)=(-1)^{q-j}Q_L^j(a,b)
 \quad(a,b\in P_L^j).
\]

\emph{Hodge--Riemann implies the signature formula.}
For \(q\geq1\), the orthogonal decomposition, the first identity in
\eqref{eq:old-5-6}, and positivity of the restriction of \(Q_L^q\) to
\(P_L^q\) give
\[
 \operatorname{sign}(Q_L^q)
 =-\operatorname{sign}(Q_L^{q-1})+\Delta_q(R).
\]
In degree zero the form is positive. Iterating this equality proves
\eqref{eq:old-5-2}.

\emph{The signature formula implies Hodge--Riemann.}
Assume that each \(Q_L^q\) is nondegenerate and satisfies \eqref{eq:old-5-2}.
By the equivalence proved at the start of the proof, \(L\) satisfies
Hard Lefschetz. In degree zero, the signature is \(1=\dim R^0\),
so the form is positive definite.

For \(q\geq1\), recall the orthogonal decomposition
\[
 R^q=LR^{q-1}\oplus P_L^q.
\]
Nondegeneracy of \(Q_L^q\) implies that its restriction to \(P_L^q\)
is nondegenerate. Moreover, the identity
\[
 Q_L^q(La,Lb)=-Q_L^{q-1}(a,b)
\]
identifies its restriction to the other summand with \(-Q_L^{q-1}\).
Therefore
\[
 \operatorname{sign}\!\left(Q_L^q|_{P_L^q}\right)
 =\operatorname{sign}(Q_L^q)+\operatorname{sign}(Q_L^{q-1})
 =\Delta_q(R).
\]
The last equality follows from the assumed signature formula \eqref{eq:old-5-2}.
Since we proved that \(\dim P_L^q=\Delta_q(R)\), the restriction is positive
definite. This proves Hodge--Riemann. This is the signature criterion of
\cite[Proposition 7.6]{AHK}, with the signs made explicit.
\end{proof}

For the classical cohomological Lefschetz decomposition, see
\cite[Section 6.2.3]{Voisin}.

\subsection{Passage to all classes in the ample cone}

We use the standard local-HR and connectedness argument of
McMullen \cite{McMullen,FK}, in the matroid formulation
\cite[Propositions 7.15--7.16]{AHK}.
The following lemma checks its ample-class hypotheses in the FY presentation.

\begin{lemma}\label{lem:ample-local}
Let \(M\) have rank at least two, and let \(L\in K_M\).
\begin{enumerate}[label=(\roman*),leftmargin=*,itemsep=4pt]
\item There are positive real numbers \(a_F\), indexed by the
nonempty proper flats, such that
\[
 L=\sum_{\varnothing<F<E}a_Fx_F.
\]
\item For every nonempty proper flat \(F\), there are ample classes \(L_{M|F}\in A^1(M|F)\) and
\(L_{M/F}\in A^1(M/F)\) such that
\[
 \varphi_F(L)=L_{M|F}\otimes1+1\otimes L_{M/F}.
\]
\end{enumerate}
\end{lemma}
\begin{proof}
For (i), choose a strictly convex piecewise-linear representative
\(\ell\) of \(L\). Apply the definition in
Section~\ref{subsec:ampleness} to the minimal cone
\(\sigma_0=\R\mathbf1_E\). There is a global linear function \(m\)
such that
\[
 (\ell-m)(\mathbf1_E)=0,\qquad
 a_F:=(\ell-m)(\mathbf1_F)>0
 \quad\text{for every }\varnothing<F<E.
\]
By Lemma~\ref{lem:FY-functions}, these values are the coefficients
of the FY generators in the class of \(\ell-m\). Subtracting \(m\)
does not change the class, so \(L=\sum_{\varnothing<F<E}a_Fx_F\).
The zero top coefficient
here is a choice of representative, not an additional relation
on \(x_E\).

For (ii), pullback to a star preserves ampleness
\cite[Proposition 4.4(2)]{AHK}. Thus \(\varphi_F(L)\), defined by
the star pullback in Definition~\ref{def:pullback}, is ample on
\(\operatorname{Star}_F\Sigma(M)\). By Lemma~\ref{lem:fan-stars},
this fan is \(\Sigma(M|F)\times\Sigma(M/F)\).
Under the degree-one decomposition
\[
 (A(M|F)\otimes A(M/F))^1
 =(A^1(M|F)\otimes1)\oplus(1\otimes A^1(M/F)),
\]
the ample cone of the product is identified with
\(K_{M|F}\times K_{M/F}\) \cite[Proposition 4.4(3)]{AHK}.
Consequently the two components of \(\varphi_F(L)\) give the
required ample classes \(L_{M|F}\) and \(L_{M/F}\).
\end{proof}

\begin{corollary}[Hodge--Riemann for classes in \(K_M\)]\label{cor:all-ample}
Suppose that, for every loopless matroid \(M\) of positive rank, there exists
\(L_0\in K_M\) satisfying the Hodge--Riemann relations in all degrees.
Then every \(L\in K_M\) satisfies Hard Lefschetz
and the Hodge--Riemann relations in all degrees.
\end{corollary}
\begin{proof}
We use the local-HR and connectedness argument of
\cite[Propositions 7.15--7.16]{AHK}, with induction on \(\rk(M)\).
In rank one, \(A(M)=\R\) and \(\deg_M(1)=1\), so the assertion holds.
Assume it holds for all loopless matroids of smaller rank.
Fix an arbitrary class \(L\in K_M\).

\emph{Hodge--Riemann on the tensor products of minor rings.}
For any nonempty proper flat \(F\), both \(M|F\) and \(M/F\) have
smaller rank. Lemma~\ref{lem:ample-local}(ii), the induction
hypothesis, and the algebraic tensor-product theorem
\cite[Proposition 7.7]{AHK} imply HR for
\[
 A(M|F)\otimes A(M/F),\qquad L_F=\varphi_F(L).
\]
This tensor product has top degree \(d-1\), with its product degree map.

\emph{Hard Lefschetz for \(L\).}
We prove injectivity of each Lefschetz map. Write
\(L=\sum_F a_Fx_F\) as in Lemma~\ref{lem:ample-local}(i).
For \(2k<d\), suppose \(v\in A^k(M)\) satisfies \(L^{d-2k}v=0\).
Set \(v_F=\varphi_F(v)\). Since \(\varphi_F\) is an algebra homomorphism
and \(L_F=\varphi_F(L)\),
\[
 L_F^{d-2k}v_F=\varphi_F\!\left(L^{d-2k}v\right)=0.
\]
The tensor product \(A(M|F)\otimes A(M/F)\) has top degree \(d-1\).
Its primitive subspace in degree \(k\) is therefore the kernel of
multiplication by
\[
 L_F^{(d-1)-2k+1}=L_F^{d-2k}.
\]
Thus \(v_F\) is primitive.
For each \(F\), apply the projection formula in
Proposition~\ref{prop:local-maps} with \(a=v^2L^{d-1-2k}\) and \(z=1\).
Since \(\psi_F(1)=x_F\), this gives
\[
\begin{aligned}
 \psi_F\bigl(v_F^2L_F^{d-1-2k}\bigr)
 &=\psi_F\bigl(\varphi_F(v^2L^{d-1-2k})\cdot1\bigr)\\
 &=v^2L^{d-1-2k}\psi_F(1)\\
 &=x_Fv^2L^{d-1-2k}.
\end{aligned}
\]
The second equality is the application of the projection formula.
The degree formula in the same proposition then gives
\[
\begin{aligned}
 Q_{L_F}^k(v_F,v_F)
 &=(-1)^k(\deg_{M|F}\otimes\deg_{M/F})
   \bigl(v_F^2L_F^{d-1-2k}\bigr)\\
 &=(-1)^k\deg_M\!\left(\psi_F(v_F^2L_F^{d-1-2k})\right)\\
 &=(-1)^k\deg_M(x_Fv^2L^{d-1-2k}).
\end{aligned}
\]
Multiplying by \(a_F\) and summing over \(F\), we obtain
\[
\begin{aligned}
 \sum_F a_F Q_{L_F}^k(v_F,v_F)
 &=(-1)^k\sum_F a_F\deg_M(x_Fv^2L^{d-1-2k})\\
 &=(-1)^k\deg_M(v^2L^{d-2k})=0.
\end{aligned}
\]
The second equality uses \(\sum_Fa_Fx_F=L\), and the final vanishing
uses \(L^{d-2k}v=0\).
Each \(v_F\) is primitive, so HR for this tensor product gives
\(Q_{L_F}^k(v_F,v_F)\geq0\), with equality only if \(v_F=0\).
Since all \(a_F>0\), the displayed equality forces \(v_F=0\)
for every \(F\). Hence
\(x_Fv=\psi_F(v_F)=0\). The proper-flat generators generate
\(A(M)\), because \eqref{eq:old-1-2} expresses \(x_E\) in terms
of them. Since \(d-k>0\), \(v\) annihilates \(A^{d-k}(M)\);
Poincar\'e duality gives \(v=0\).
Thus the Lefschetz map is injective and, by Poincar\'e duality,
an isomorphism. 
Since \(L\) was arbitrary, this proves Hard Lefschetz for every
class in \(K_M\).

\emph{Hodge--Riemann for \(L\).}
Choose \(L_0\) provided by the hypothesis
and join it to \(L\) by \(L_t=(1-t)L_0+tL\),
\(0\le t\le1\). This segment lies in \(K_M\) because \(K_M\)
is convex. The HL just proved makes
every \(Q_{L_t}^k\) nondegenerate. The eigenvalues vary continuously
and remain nonzero, so \(Q_{L_t}^k\) has the same signature as
\(Q_{L_0}^k\) for every \(t\in[0,1]\).
Lemma~\ref{lem:full-form} gives HR at \(t=1\).
\end{proof}

Corollary~\ref{thm:main}, together with the rank-one case above,
supplies the hypothesis of Corollary~\ref{cor:all-ample}.

\section{Relation to earlier proofs}\label{sec:dependencies}

In \cite[Section 8.1]{AHK}, an ample class after a matroidal flip
is obtained by perturbing a pullback class. Rescaling elements in the Gysin
summands gives a limiting form that is the direct sum of the Hodge--Riemann
form for the original ample class and a form on the tensor product of a
contraction ring with a projective-space ring. The signatures of these
limiting forms follow from inductive HR for the ring before the flip and
for the contraction. Stability of signatures gives HR for small positive
perturbations.

In the non-coloop deletion step for the ordinary Chow ring
\cite[Section 4]{BHMPW},
the pullback of an ample class from the deletion is nef. The
semismall decomposition is orthogonal for the Hodge--Riemann forms
defined by this nef pullback class, and its
summands are identified with the deletion ring and tensor products
of smaller matroid rings, with degree shifts. Inductive HR proves
HL and HR for the nef pullback itself. Sufficiently small ample
perturbations of this class also satisfy HR. This is the semismall deletion
decomposition, not the \(\alpha\)-decomposition used here.

As in \cite[Definition 8.6 and Proposition 8.7]{AHK}, we express
the forms in rescaled bases and use stability of signatures at a nondegenerate limit.
Here every limiting block is a Hodge--Riemann form for a product
of projective spaces (Proposition~\ref{prop:block-limit}).
Classical HR therefore determines all block signatures without
an assumption of matroid HR. This gives an ample class satisfying
HR without flip or deletion induction. The subsequent extension
to all ample classes still uses local HR and induction on rank.

Amini--Piquerez \cite[Section 1.9]{APfans} and Hsiao \cite{Hsiao}
also prove matroid HR using induction on rank and deletion of elements.
The two proofs realize the deletion step through different operations on fans.
Amini--Piquerez use tropical modifications, stellar subdivisions, and
inverse stellar subdivisions. The description of deletion as a tropical
modification, with divisor given by the contraction, goes back to Shaw
\cite{Shaw}. Amini--Piquerez \cite{APvarieties} also establish Hodge theory for smooth
projective tropical varieties. Hsiao uses the factorization of deletion developed in
Hsiao--Karu--Yang \cite{HKY}: the deletion projection factors through
blowdown maps associated with star subdivisions at two-dimensional cones,
followed by a projection inducing a Chow-ring isomorphism.

Pagaria--Pezzoli \cite[Theorem 4.21]{PP} prove the
K\"ahler package for polymatroid Chow rings with geometric building
sets and classes in their \(\sigma\)-cone, which consists of strictly
positive combinations of the simplicial classes. Their proof uses induction
on rank and building-set size and the perturbation argument of
\cite[Proposition 8.2]{AHK}, applied in \cite[Theorem 4.19]{PP}.
For matroids with arbitrary building sets, \cite[Remark 4.23]{PP}
also explains how to extend the result to the full ample cone.
Crowley--\allowbreak Huh--\allowbreak Larson--\allowbreak
Simpson--\allowbreak Wang \cite[Corollary 4.7]{CHLSW} identify these
rings with fan Chow rings and extend HR to all strictly convex
classes on those fans. They apply AHK to the multisymmetric matroid
associated to the polymatroid, then transfer the K\"ahler package to the
polymatroid fan using Ardila--Denham--Huh \cite[Theorem 1.6]{ADH}:
the K\"ahler package is preserved between simplicial fan structures
with the same support and nonempty ample cones.

Finally, Mikami \cite[Theorems 1.1 and 1.6]{Mikami} develops an
analytic framework using harmonic forms and K\"ahler identities.
The required regularity assumption on weak solutions of tropical Laplacian equations
\cite[Assumption 6.5]{Mikami} remains unproved for general compactified
Bergman fans in the cited version. Establishing the regularity assumption
would yield an analytic proof avoiding flips, element deletion, and
induction on rank through stars.
\bibliographystyle{permutahedral}
\bibliography{references}

\begin{thebibliography}{99}

\bibitem[ADH]{ADH}
F.~Ardila, G.~Denham, and J.~Huh,
\emph{{Lagrangian geometry of matroids}},
J. Amer. Math. Soc. \textbf{36} (2023), no.~3, 727--794.
\url{https://doi.org/10.1090/jams/1009}

\bibitem[AHK]{AHK}
K.~Adiprasito, J.~Huh, and E.~Katz,
\emph{{Hodge theory for combinatorial geometries}},
Ann. of Math. (2) \textbf{188} (2018), no.~2, 381--452.
\url{https://doi.org/10.4007/annals.2018.188.2.1}

\bibitem[AK]{AK}
F.~Ardila and C.~J. Klivans,
\emph{{The Bergman complex of a matroid and phylogenetic trees}},
J. Combin. Theory Ser. B \textbf{96} (2006), no.~1, 38--49.
\url{https://doi.org/10.1016/j.jctb.2005.06.004}

\bibitem[ALOV]{ALOV}
N.~Anari, K.~Liu, S.~Oveis~Gharan, and C.~Vinzant,
\emph{{Log-concave polynomials III: Mason's ultra-log-concavity conjecture for
  independent sets of matroids}},
Proc. Amer. Math. Soc. \textbf{152} (2024), no.~5, 1969--1981.
\url{https://doi.org/10.1090/proc/16724}

\bibitem[AOV]{AOV}
N.~Anari, S.~Oveis~Gharan, and C.~Vinzant,
\emph{{Log-concave polynomials, I: Entropy and a deterministic approximation
  algorithm for counting bases of matroids}},
Duke Math. J. \textbf{170} (2021), no.~16, 3459--3504.
\url{https://doi.org/10.1215/00127094-2020-0091}

\bibitem[AP1]{APfans}
O.~Amini and M.~Piquerez,
\emph{{Hodge theory for tropical fans}},
Bull. Soc. Math. France \textbf{154} (2026), no.~3, 713--809.
\url{https://doi.org/10.24033/bsmf.2931}
arXiv:2310.15367v1 (2023).
\url{https://arxiv.org/abs/2310.15367v1}

\bibitem[AP2]{APvarieties}
O.~Amini and M.~Piquerez,
\emph{{Hodge theory for tropical varieties}},
arXiv:2007.07826.
\url{https://arxiv.org/abs/2007.07826}

\bibitem[BC]{BC}
S.~Backman and F.~Castillo,
\emph{{Polytopal bases for barycentric subdivisions}},
arXiv:2608.22541v1 (2026).
\url{https://arxiv.org/abs/2608.22541v1}

\bibitem[BDF]{BDF}
C.~Bibby, G.~Denham, and E.~M. Feichtner,
\emph{{A Leray model for the Orlik--Solomon algebra}},
Int. Math. Res. Not. \textbf{2022} (2022), no.~24, 19105--19174.
\url{https://doi.org/10.1093/imrn/rnab131}

\bibitem[BES]{BES}
S.~Backman, C.~Eur, and C.~Simpson,
\emph{{Simplicial generation of Chow rings of matroids}},
J. Eur. Math. Soc. \textbf{26} (2024), no.~11, 4491--4535.
\url{https://doi.org/10.4171/JEMS/1350}

\bibitem[BDNPP]{BDNPP}
S.~Backman, G.~Dorpalen-Barry, A.~Nathanson, E.~Partida, and N.~Prime,
\emph{{Line Shellings of Geometric Lattices}},
arXiv:2601.05119 (2026).
\url{https://arxiv.org/abs/2601.05119}

\bibitem[BH]{BH}
P.~Br{\"a}nd{\'e}n and J.~Huh,
\emph{{Lorentzian polynomials}},
Ann. of Math. (2) \textbf{192} (2020), no.~3, 821--891.
\url{https://doi.org/10.4007/annals.2020.192.3.4}

\bibitem[BHMPW]{BHMPW}
T.~Braden, J.~Huh, J.~P. Matherne, N.~Proudfoot, and B.~Wang,
\emph{{A semi-small decomposition of the Chow ring of a matroid}},
Adv. Math. \textbf{409} (2022), Paper No.~108646, 49 pp.
\url{https://doi.org/10.1016/j.aim.2022.108646}

\bibitem[Bil]{Billera}
L.~J. Billera,
\emph{{The algebra of continuous piecewise polynomials}},
Adv. Math. \textbf{76} (1989), no.~2, 170--183.
\url{https://doi.org/10.1016/0001-8708(89)90047-9}

\bibitem[BL]{BL}
P.~Br{\"a}nd{\'e}n and J.~Leake,
\emph{{Lorentzian polynomials on cones}},
Forum Math. Sigma \textbf{14} (2026), Paper No.~e16, 34 pp.
\url{https://doi.org/10.1017/fms.2025.10154}

\bibitem[CHLSW]{CHLSW}
C.~Crowley, J.~Huh, M.~Larson, C.~Simpson, and B.~Wang,
\emph{{The Bergman fan of a polymatroid}},
Trans. Amer. Math. Soc. \textbf{379} (2026), no.~5, 3239--3256.
\url{https://doi.org/10.1090/tran/9492}

\bibitem[Cor]{Coron}
B.~Coron,
\emph{{Matroids, Feynman categories, and Koszul duality}},
Duke Math. J. \textbf{174} (2025), no.~11, 2303--2381.
\url{https://doi.org/10.1215/00127094-2024-0077}

\bibitem[DR]{DR}
J.~Dastidar and D.~Ross,
\emph{{Matroid psi classes}},
Selecta Math. (N.S.) \textbf{28} (2022), no.~3, Paper No.~55, 38 pp.
\url{https://doi.org/10.1007/s00029-022-00771-5}

\bibitem[DCP]{DCP}
C.~De~Concini and C.~Procesi,
\emph{{Wonderful models of subspace arrangements}},
Selecta Math. (N.S.) \textbf{1} (1995), no.~3, 459--494.
\url{https://doi.org/10.1007/BF01589496}

\bibitem[Eur]{Eur}
C.~Eur,
\emph{{Divisors on matroids and their volumes}},
J. Combin. Theory Ser. A \textbf{169} (2020), Paper No.~105135.
\url{https://doi.org/10.1016/j.jcta.2019.105135}

\bibitem[FY]{FY}
E.~M. Feichtner and S.~Yuzvinsky,
\emph{{Chow rings of toric varieties defined by atomic lattices}},
Invent. Math. \textbf{155} (2004), no.~3, 515--536.
\url{https://doi.org/10.1007/s00222-003-0327-2}

\bibitem[FK]{FK}
B.~Fleming and K.~Karu,
\emph{{Hard Lefschetz theorem for simple polytopes}},
J. Algebraic Combin. \textbf{32} (2010), 227--239.
\url{https://doi.org/10.1007/s10801-009-0212-1}

\bibitem[HK]{HK}
J.~Huh and E.~Katz,
\emph{{Log-concavity of characteristic polynomials and the Bergman fan of
  matroids}},
Math. Ann. \textbf{354} (2012), no.~3, 1103--1116.
\url{https://doi.org/10.1007/s00208-011-0777-6}

\bibitem[HKY]{HKY}
A.~Hsiao, K.~Karu, and J.~Yang,
\emph{{Mixed volumes of matroids}},
Discrete Comput. Geom. \textbf{76} (2026), no.~3, 1474--1502.
\url{https://doi.org/10.1007/s00454-026-00832-y}

\bibitem[Hsi]{Hsiao}
A.~Hsiao,
\emph{{Hodge theory of matroids by star subdivisions}},
arXiv:2509.10909v1 (2025).
\url{https://arxiv.org/abs/2509.10909v1}

\bibitem[Lar]{Larson}
M.~Larson,
\emph{{Straightening laws for Chow rings of matroids}},
J. Algebra \textbf{672} (2025), 50--70.
\url{https://doi.org/10.1016/j.jalgebra.2025.02.033}

\bibitem[LLPP]{LLPP}
M.~Larson, S.~Li, S.~Payne, and N.~Proudfoot,
\emph{{K-rings of wonderful varieties and matroids}},
Adv. Math. \textbf{441} (2024), 109554.
\url{https://doi.org/10.1016/j.aim.2024.109554}

\bibitem[McM]{McMullen}
P.~McMullen,
\emph{{On simple polytopes}},
Invent. Math. \textbf{113} (1993), no.~2, 419--444.
\url{https://doi.org/10.1007/BF01244313}

\bibitem[Mik]{Mikami}
R.~Mikami,
\emph{{On tropical Hodge theory for tropical varieties}},
arXiv:2303.09809v3 (2023).
\url{https://arxiv.org/abs/2303.09809v3}

\bibitem[NOR]{NOR}
L.~Nowak, P.~O'Melveny, and D.~Ross,
\emph{{Mixed volumes of normal complexes}},
Discrete Comput. Geom. \textbf{74} (2025), no.~1, 135--176.
\url{https://doi.org/10.1007/s00454-024-00662-w}

\bibitem[NR]{NR}
A.~Nathanson and D.~Ross,
\emph{{Tropical fans and normal complexes}},
Adv. Math. \textbf{420} (2023), 108981.
\url{https://doi.org/10.1016/j.aim.2023.108981}

\bibitem[PP]{PP}
R.~Pagaria and G.~M. Pezzoli,
\emph{{Hodge theory for polymatroids}},
Int. Math. Res. Not. \textbf{2023} (2023), no.~23, 20118--20168.
\url{https://doi.org/10.1093/imrn/rnad001}.
For the theorem numbering used here, see arXiv:2105.04214v2.
\url{https://arxiv.org/abs/2105.04214v2}

\bibitem[Pos]{Postnikov}
A.~Postnikov,
\emph{{Permutohedra, associahedra, and beyond}},
Int. Math. Res. Not. \textbf{2009} (2009), no.~6, 1026--1106.
\url{https://doi.org/10.1093/imrn/rnn153}

\bibitem[Ros]{Ross}
D.~Ross,
\emph{{Lorentzian fans}},
Int. Math. Res. Not. \textbf{2023} (2023), no.~22, 19697--19742.
\url{https://doi.org/10.1093/imrn/rnad239}

\bibitem[Sha]{Shaw}
K.~M. Shaw,
\emph{{A tropical intersection product in matroidal fans}},
SIAM J. Discrete Math. \textbf{27} (2013), no.~1, 459--491.
\url{https://doi.org/10.1137/110850141}

\bibitem[Voi]{Voisin}
C.~Voisin,
\emph{{Hodge Theory and Complex Algebraic Geometry I}},
translated by L.~Schneps,
Cambridge Studies in Advanced Mathematics \textbf{76},
Cambridge University Press, Cambridge, 2002.
\url{https://doi.org/10.1017/CBO9780511615344}

\bibitem[Yuz]{Yuz}
S.~Yuzvinsky,
\emph{{Small rational model of subspace complement}},
Trans. Amer. Math. Soc. \textbf{354} (2002), no.~5, 1921--1945.
\url{https://doi.org/10.1090/S0002-9947-02-02924-0}

\end{thebibliography}

\end{document}